\documentclass{article}
\usepackage[utf8]{inputenc}
\usepackage{amsmath}
\usepackage{amssymb}
\usepackage{color}
\pdfoutput=1
\usepackage{geometry}
\usepackage{graphicx,url}
\usepackage{amsthm}
\usepackage{appendix}
\usepackage{subfig}

\usepackage{mathrsfs}
\usepackage{mathtools}
\usepackage[hidelinks,pdfusetitle]{hyperref}
\newtheorem{theorem}{Theorem}

\newtheorem{lemma}{Lemma}

\newtheorem{corollary}[theorem]{Corollary}
\newtheorem{definition}{Definition}

\numberwithin{equation}{section}

\allowdisplaybreaks
\date{\today}
\title{Dependence structure and scaling limit of the
  Riemann-Liouville integrated telegraph process}
\author{Alessandra Meoli}
\hypersetup{
  pdfkeywords={Telegraph process, Riemann-Liouville fractional integral, covariance function, long-range dependence, functional limit theorem, Humbert functions}
}
\begin{document}

\maketitle

\begin{abstract}
We consider a fractional generalization of the classical telegraph process
in which the displacement of a particle is described by the
Riemann-Liouville integral of a telegraph signal with a fixed initial
velocity and possibly unequal switching rates. We derive analytical expressions for the mean, variance and
covariance of the process, making use of special functions of one and two
variables. Particular attention is paid to the role of the order of
integration in the large-time behavior of the variance and the correlation
function. We investigate long-range dependence by examining the asymptotic
decay of correlations when one observation time is fixed and the other tends
to infinity. Finally, we investigate the weak convergence of the centered
and suitably rescaled process in the space of continuous functions on the
unit interval, equipped with the uniform norm.


\end{abstract}

\section{Introduction}

The classical telegraph process has its origins in the pioneering works of
Goldstein~\cite{gold} and Kac~\cite{kac} on the probabilistic interpretation
of the telegraph equation. It describes the motion of a particle traveling
along the real line at constant speed and reversing its direction at random
switching times governed by a homogeneous Poisson process. The
distributional properties and the covariance structure of this process were
investigated by Orsingher~\cite{Orsingher1987}. A more general setting,
allowing for different velocities and switching rates, was considered by
L\'opez and Ratanov~\cite{lopez2014asymmetric}. In both the symmetric and
asymmetric settings, the underlying velocity process is a two-state
continuous-time Markov chain with an exponentially decaying covariance
function. A fractional generalization of the alternating Poisson process
governing the velocity reversals was introduced by Di Crescenzo and
Meoli~\cite{DiCrescenzoMeoli2016}. In the present paper, we retain the
Markovian switching mechanism and investigate the effect of
Riemann-Liouville fractional integration of the velocity on the dependence
structure of the resulting process.

\smallskip
The displacement of the particle up to a given time is entirely determined
by the occupation times of the two velocity states. When ordinary
integration is replaced by Riemann-Liouville fractional integration, the
contribution of each velocity state also depends on when it is visited. In
particular, for \(0<\alpha<1\), the power-law decay of the fractional kernel
assigns greater weight to more recent values of the velocity, while
retaining information about its entire past. It is therefore natural to
investigate how the order of integration affects the dependence between
observations of the resulting process taken far apart in time.

\smallskip
Fractional integrals of telegraph signals have been investigated in
connection with generalized randomly accelerated motions and run-and-tumble
dynamics. In the case of equal switching rates and a fixed initial velocity,
Meoli~\cite{meoli2021some} obtained explicit expressions for the mean and
variance of the process, as well as for its distribution function
conditional on a sufficiently small number of velocity reversals. Assuming
that the two initial directions are equally likely, Dean, Majumdar and
Schawe~\cite{DeanMajumdarSchawe2021} derived an exact expression for the
mean squared displacement and identified a transition in its large-time
behavior at the integration order \(\alpha=1/2\). More precisely, the mean
squared displacement approaches a finite positive limit for
\(0<\alpha<1/2\), grows logarithmically for \(\alpha=1/2\) and increases
according to a power law for \(\alpha>1/2\). Their analysis relies on the
introduction of an auxiliary process sharing the same one-dimensional
distributions as the original process. As pointed out by the authors, this
distributional equivalence does not generally extend to the two-dimensional
distributions. In their concluding remarks, they explicitly identify the
computation of multitime correlation functions as a direction for future
research.

\smallskip
Allowing for unequal switching rates, Ratanov~\cite{ratanov5192391note}
derived expressions for the first two moments of the fractionally integrated
telegraph process. More recently, L\'opez-Alfonso and
Ratanov~\cite{LopezAlfonsoRatanov2026} introduced a fractional
Kac--Ornstein--Uhlenbeck process driven by a fractionally integrated
telegraph signal. For \(0<\alpha\leq 1\), their model reduces to the
fractionally integrated telegraph process when both the mean-reversion rate
and the initial position are set to zero. Their results include an integral
representation of the covariance for possibly unequal switching rates and,
in the symmetric case, a functional Gaussian limit under Kac's scaling for
\(1/2<\alpha\leq 1\).

\smallskip
In this paper, we consider the Riemann-Liouville fractional integral of an
alternating telegraph signal taking values in \(\{-1,1\}\), with possibly
unequal switching rates and a fixed initial state. Our first contribution
consists in deriving explicit expressions for the mixed second moment and
the covariance of the process at two arbitrary times, valid for every
integration order \(\alpha>0\). When the switching rates are equal, the
mixed second moment is independent of the initial direction of motion.
Consequently, for unit speed, our result also yields the two-time
correlation function of the process studied by Dean, Majumdar and
Schawe~\cite{DeanMajumdarSchawe2021}, thus providing an explicit answer to
the question raised in their concluding remarks for the case of two
observation times. Both expressions involve Kummer's confluent
hypergeometric function and the Humbert functions \(\phi_1\) and \(\Xi_1\).
By taking equal observation times, we obtain an explicit expression for the
variance in terms of generalized hypergeometric functions of a single
variable.

\smallskip
We then investigate the large-time behavior of the variance for
\(0<\alpha<1\). We show that, even in the presence of unequal switching
rates and a fixed initial velocity, the variance exhibits the same three
asymptotic regimes as the mean squared displacement in the symmetric model
considered by Dean, Majumdar and Schawe~\cite{DeanMajumdarSchawe2021}. For
each regime, we explicitly determine the corresponding asymptotic constant.
A natural question is whether and how the transition at \(\alpha=1/2\)
affects the asymptotic decay of the correlation function as one observation
time tends to infinity while the other remains fixed.

\smallskip
We show that, for \(0<\alpha<1\), the covariance decays according to a power
law, with a decay exponent that decreases linearly with the order of
integration. The asymptotic behavior of the correlation, however, depends on
the corresponding variance regime. For \(0<\alpha<1/2\), the correlation
inherits the decay exponent of the covariance, whereas for \(1/2<\alpha<1\),
its decay exponent remains equal to \(1/2\), independently of the order of
integration. Consequently, the process exhibits long-range dependence in
both regimes, according to the definition for nonstationary processes
adopted by Maheshwari and Vellaisamy~\cite{MaheshwariVellaisamy2016}. At the
critical order \(\alpha=1/2\), the logarithmic growth of the variance
introduces a logarithmic correction to the decay of the correlation, which
remains nonintegrable at infinity despite failing to satisfy the power-law
condition required by this definition.

\smallskip
An interesting consequence of these results is that convergence of the
variance to a finite limit is compatible with long-range dependence.
Moreover, for \(1/2<\alpha<1\), increasing the order of integration affects
the growth rate of the variance while leaving the decay exponent of the
correlation unchanged.

\smallskip
Finally, we investigate the asymptotic behavior of the process when the
observation times are rescaled simultaneously. For \(1/2<\alpha<1\), the
asymptotic behavior of the variance suggests a natural normalization of the
centered process. Under this normalization, we establish weak convergence in
the space of continuous functions on the unit interval, equipped with the
uniform norm, to a Riemann-Liouville Gaussian process. The switching rates
may differ, and their contribution to the scale parameter of the limiting
process is determined explicitly. Our proof combines a functional limit
theorem for integrated alternating renewal processes due to Pedicone and
Cinque~\cite{Pedicone_Cinque_2026} with a uniform moment estimate for
integrals of the centered telegraph signal against square-integrable
deterministic functions. The latter allows us to control the contribution of
the fractional kernel near its singularity and to establish tightness.

\smallskip
The remainder of the paper is organized as follows. In
Section~\ref{sec:rl-telegraph}, we introduce the Riemann-Liouville
integrated telegraph process and derive explicit expressions for its mixed
second moment and covariance. Section~\ref{sec:rl-telegraph-variance} is
devoted to the variance and its large-time behavior. In
Section~\ref{sec:rl-telegraph-lrd}, we investigate the asymptotic decay of
the covariance and correlation functions and establish the long-range
dependence properties of the process.
Section~\ref{sec:rl-telegraph-scaling-limit} deals with the functional
Gaussian scaling limit. Section~\ref{sec:concluding-remarks} contains some
concluding remarks. Appendix~\ref{app:special-functions-calculations}
collects the integral representations and identities for the special
functions used throughout the paper, while
Appendix~\ref{app:mixed-moment-calculation} provides the detailed
calculations leading to the expression for the mixed second moment.

\section{The Riemann-Liouville integrated telegraph process and its covariance structure}

We derive an explicit expression for the covariance of the
Riemann-Liouville integral of a telegraph signal with possibly unequal
switching rates. The formula holds for every integration order $\alpha>0$.
We use it in Sections~\ref{sec:rl-telegraph-variance}
and~\ref{sec:rl-telegraph-lrd} to study the variance and the large-time
behavior of the correlation.

\label{sec:rl-telegraph}

\subsection{The alternating telegraph signal}

Let $(\Omega,\mathcal F,\mathbb P)$ be a probability space and let
$\{T_n\}_{n\geq 1}$ be a sequence of independent random variables such that
\[
T_{2k+1}\sim \operatorname{Exp}(\lambda_0),
\qquad
T_{2k+2}\sim \operatorname{Exp}(\lambda_1),
\qquad k\in\mathbb N_0,
\]
where $\lambda_0,\lambda_1>0$, and $\operatorname{Exp}(\lambda)$ denotes
the exponential distribution with rate $\lambda$. Let
\[
\tau_0=0,
\qquad
\tau_n=\sum_{j=1}^n T_j,
\qquad n\geq 1,
\]
and define the alternating counting process
\[
N(t)=\max\{n\geq 0:\tau_n\leq t\},
\qquad t\geq 0.
\]
The associated alternating telegraph signal, starting from $1$, is defined by
\begin{equation}
Y(t)=(-1)^{N(t)},
\qquad t\geq 0.
\label{eq:alternating_signal}
\end{equation}
Thus, the signal switches from $1$ to $-1$ with rate $\lambda_0$ and
from $-1$ to $1$ with rate $\lambda_1$. Consequently,
$\{Y(t)\}_{t\geq 0}$ is a continuous-time Markov chain on $\{1,-1\}$
with generator
\[
Q=
\begin{pmatrix}
-\lambda_0 & \lambda_0\\
\lambda_1 & -\lambda_1
\end{pmatrix},
\]
where the states are ordered as $1,-1$. For background on asymmetric
telegraph processes and their transition structure, see, for instance,
L\'opez and Ratanov~\cite{lopez2014asymmetric}. For later use, we recall the first and mixed second moments of the alternating telegraph signal. These follow by setting \(c_0=1\) and \(c_1=-1\)
in Eqs.~(2.2)--(2.4) of Proposition~2.1 in Ratanov and Turov~\cite{RatanovTurov2025}. For
$y\in\{-1,1\}$, let $\mathbb E_y$ denote expectation for the same
Markov chain starting from $Y(0)=y$. Then,
\begin{equation}
\mathbb E_y[Y(t)]
=
\frac{\lambda_1-\lambda_0}{\lambda_0+\lambda_1}
+
\left(
y-\frac{\lambda_1-\lambda_0}{\lambda_0+\lambda_1}
\right)
e^{-(\lambda_0+\lambda_1)t},
\qquad t\geq 0.
\label{eq:mean_signal_initial_y}
\end{equation}
In particular, since the signal in \eqref{eq:alternating_signal} starts
from $Y(0)=1$, we have
\begin{equation}
\mathbb E[Y(t)]
=
\frac{\lambda_1-\lambda_0}{\lambda_0+\lambda_1}
+
\frac{2\lambda_0}{\lambda_0+\lambda_1}
e^{-(\lambda_0+\lambda_1)t},
\qquad t\geq 0.
\label{eq:mean_signal}
\end{equation}
Moreover, for $s,t\geq 0$, the second-order moment of the alternating telegraph
signal is given by
\begin{align}
\mathbb E[Y(s)Y(t)]
&=
\frac{2\lambda_0(\lambda_0-\lambda_1)}
     {(\lambda_0+\lambda_1)^2}
e^{-(\lambda_0+\lambda_1)\min\{s,t\}}
\left(
e^{-(\lambda_0+\lambda_1)|t-s|}-1
\right)
\nonumber\\
&\quad+
\frac{4\lambda_0\lambda_1}
     {(\lambda_0+\lambda_1)^2}
e^{-(\lambda_0+\lambda_1)|t-s|}
+
\frac{(\lambda_0-\lambda_1)^2}
     {(\lambda_0+\lambda_1)^2}.
\label{eq:second_moment_signal}
\end{align}

When \(\lambda_0=\lambda_1=\lambda\), these expressions recover the corresponding moments of the classical symmetric telegraph signal.

\subsection{Definition and covariance structure}

Let $Y$ be the alternating telegraph signal defined in
\eqref{eq:alternating_signal}. For $\alpha>0$, we define its
Riemann-Liouville fractional integral by
\begin{equation}
    X_1^\alpha(t):=\frac{1}{\Gamma(\alpha)}
    \int_0^t (t-u)^{\alpha-1}Y(u)\,du,
    \qquad t\geq 0.
    \label{eq:rl-telegraph-definition}
\end{equation}
Here \(\Gamma\) denotes the gamma function.
The subscript $1$ indicates the initial state $Y(0)=1$,
and $X_1^\alpha(0)=0$.

When $\lambda_0=\lambda_1$, the counting process $N$ is a
homogeneous Poisson process, and $X_1^\alpha$ coincides with
the process studied by Meoli~\cite{meoli2021some}.
Here we allow the two switching rates to differ.

Since $|Y(u)|=1$, the integral in
\eqref{eq:rl-telegraph-definition} is absolutely convergent
for every $t>0$, and
\begin{equation}
    \bigl|X_1^\alpha(t)\bigr|
    \leq
    \frac{1}{\Gamma(\alpha)}
    \int_0^t (t-u)^{\alpha-1}\,du
    =
    \frac{t^\alpha}{\Gamma(\alpha+1)},
    \qquad t>0.
    \label{eq:rl-telegraph-bound}
\end{equation}
Consequently, $X_1^\alpha(t)$ has finite absolute moments
of every positive order. For $\alpha=1$, it reduces to
the usual time integral of the alternating telegraph signal. For $t>0$, since $|Y(u)|=1$ and
\[
    \int_0^t (t-u)^{\alpha-1}\mathbb{E}[|Y(u)|]\,du
    =\frac{t^\alpha}{\alpha}<\infty,
\]
Fubini's theorem applied to
\eqref{eq:rl-telegraph-definition} yields
\[
    \mathbb{E}\bigl[X_1^\alpha(t)\bigr]
    =
    \frac{1}{\Gamma(\alpha)}
    \int_0^t (t-u)^{\alpha-1}\mathbb{E}[Y(u)]\,du.
\]
Substituting \eqref{eq:mean_signal} and using
\eqref{eq:app-beta-exponential} with $r=t$, $\nu=1$,
$\mu=\alpha$, and $\beta=-(\lambda_0+\lambda_1)$, we obtain
\begin{equation}
    \begin{aligned}
        \mathbb{E}\bigl[X_1^\alpha(t)\bigr]
        &=
        \frac{t^\alpha}{\Gamma(\alpha+1)}
        \left[
            \frac{\lambda_1-\lambda_0}{\lambda_0+\lambda_1}
            +
            \frac{2\lambda_0}{\lambda_0+\lambda_1}
            \,{}_1F_1\!\left(
                1;\alpha+1;-(\lambda_0+\lambda_1)t
            \right)
        \right],
        \qquad t\geq0.
    \end{aligned}
    \label{eq:rl-telegraph-mean}
\end{equation}
Here \({}_1F_1\) denotes Kummer's confluent hypergeometric function,
defined by the series in Appendix~\ref{app:special-functions}
with $p=q=1$.
The identity at $t=0$ follows directly from
\eqref{eq:rl-telegraph-definition}.

For $0<\alpha\leq1$, \eqref{eq:rl-telegraph-mean} agrees
with Eq.~(14) in Theorem~3.2 of Ratanov~\cite{ratanov5192391note}
upon setting $c_0=1$, $c_1=-1$ and $\varepsilon(0)=0$
and applying Kummer's transformation
\eqref{eq:app-kummer-transformation}.
The derivation above establishes
\eqref{eq:rl-telegraph-mean} for every $\alpha>0$.

We now investigate the covariance structure of $X_1^\alpha$.
We first derive an explicit expression for its mixed second
moment at two arbitrary times. Together with
\eqref{eq:rl-telegraph-mean}, this will yield the covariance
and, by taking equal times, the variance.

\begin{theorem}
\label{thm:rl-telegraph-mixed-moment}
Let $\alpha>0$. For $0<s\leq t$, the mixed second moment
of the Riemann-Liouville integrated telegraph process
$X_1^\alpha$ is given by
\begin{equation}
    \begin{aligned}
        &\mathbb{E}\bigl[X_1^\alpha(s)X_1^\alpha(t)\bigr]
        \\
        &=
        \frac{s^\alpha t^\alpha}
             {\Gamma(\alpha+1)^2(\lambda_0+\lambda_1)^2}
        \Bigg\{
        2\lambda_0(\lambda_0-\lambda_1)
        \Bigg[
            {}_1F_1\!\left(
                1;\alpha+1;-(\lambda_0+\lambda_1)s
            \right)
        \\
        &\qquad
            +{}_1F_1\!\left(
                1;\alpha+1;-(\lambda_0+\lambda_1)t
            \right)
            -2
        \\
        &\qquad
            +\frac{2(\lambda_0+\lambda_1)s}{\alpha+1}
            \phi_1\!\left(
                1,-\alpha;\alpha+2;
                \frac{s}{t},-(\lambda_0+\lambda_1)s
            \right)
        \Bigg]
        \\
        &\qquad
        -\frac{4\alpha\lambda_0\lambda_1s}{(\alpha+1)t}
        \Bigg[
            \Xi_1\!\left(
                1,1,1-\alpha;\alpha+2;
                \frac{s}{t},(\lambda_0+\lambda_1)s
            \right)
        \\
        &\hspace{48mm}
            -\Xi_1\!\left(
                1,1,1-\alpha;\alpha+2;
                \frac{s}{t},-(\lambda_0+\lambda_1)s
            \right)
        \Bigg]
        \\
        &\qquad
        +4\lambda_0\lambda_1
        \,{}_1F_1\!\left(
            1;\alpha+1;-(\lambda_0+\lambda_1)t
        \right)
        {}_1F_1\!\left(
            1;\alpha+1;(\lambda_0+\lambda_1)s
        \right)
        \\
        &\qquad
        +(\lambda_0-\lambda_1)^2
        \Bigg\}.
    \end{aligned}
    \label{eq:rl-telegraph-mixed-moment}
\end{equation}
Here $\phi_1$ and $\Xi_1$ denote the Humbert functions defined
by the double series \eqref{eq:app-phi1-series} and
\eqref{eq:app-xi1-series}, respectively.
For $s=t$, we use their continuous extensions to $x=1$,
where $x=s/t$, as justified after \eqref{eq:app-phi1-integral}
and \eqref{eq:app-xi1-alpha-integral}.
For $s=0$, the mixed second moment is zero.
\end{theorem}

\begin{proof}
Let $0<s\leq t$. By \eqref{eq:rl-telegraph-definition}
and Fubini's theorem,
\begin{equation}
    \begin{aligned}
        \mathbb{E}\bigl[X_1^\alpha(s)X_1^\alpha(t)\bigr]
        &=
        \frac{1}{\Gamma(\alpha)^2}
        \int_0^t\int_0^s
        (t-u)^{\alpha-1}(s-v)^{\alpha-1}
        \mathbb{E}[Y(u)Y(v)]\,dv\,du.
    \end{aligned}
    \label{eq:rl-telegraph-mixed-moment-integral}
\end{equation}
Indeed, since $|Y(u)Y(v)|=1$,
\[
    \int_0^t\int_0^s
    (t-u)^{\alpha-1}(s-v)^{\alpha-1}
    \mathbb{E}[|Y(u)Y(v)|]\,dv\,du
    =
    \frac{s^\alpha t^\alpha}{\alpha^2}<\infty.
\]

Using the identity
$\min(u,v)+|u-v|=\max(u,v)$, we rewrite
\eqref{eq:second_moment_signal} as
\begin{equation}
    \begin{aligned}
        \mathbb{E}[Y(u)Y(v)]
        &=
        \frac{2\lambda_0(\lambda_0-\lambda_1)}
             {(\lambda_0+\lambda_1)^2}
        \left[
            e^{-(\lambda_0+\lambda_1)\max(u,v)}
            -
            e^{-(\lambda_0+\lambda_1)\min(u,v)}
        \right]
        \\
        &\quad+
        \frac{4\lambda_0\lambda_1}
             {(\lambda_0+\lambda_1)^2}
        e^{-(\lambda_0+\lambda_1)|u-v|}
        +
        \frac{(\lambda_0-\lambda_1)^2}
             {(\lambda_0+\lambda_1)^2}.
    \end{aligned}
    \label{eq:signal-second-moment-min-max}
\end{equation}
The dependence on $\min(u,v)$, $\max(u,v)$, and $|u-v|$
leads us to split the integration domain into
\begin{equation}
    \begin{aligned}
        D_1&=\{(u,v):0\leq v\leq u\leq s\},\\
        D_2&=\{(u,v):0\leq u\leq v\leq s\},\\
        D_3&=\{(u,v):0\leq v\leq s\leq u\leq t\}.
    \end{aligned}
    \label{eq:rl-telegraph-integration-regions}
\end{equation}
These regions cover $[0,t]\times[0,s]$, and their
pairwise intersections have two-dimensional Lebesgue
measure zero. On $D_1$ and $D_3$, we have $v\leq u$,
whereas on $D_2$ we have $u\leq v$.

For $j=1,2,3$, define
\begin{equation}
    \begin{aligned}
        I_{j,A}
        &:=
        \iint_{D_j}
        (t-u)^{\alpha-1}(s-v)^{\alpha-1}
        e^{-(\lambda_0+\lambda_1)\max(u,v)}
        \,dv\,du,
        \\
        I_{j,B}
        &:=
        \iint_{D_j}
        (t-u)^{\alpha-1}(s-v)^{\alpha-1}
        e^{-(\lambda_0+\lambda_1)\min(u,v)}
        \,dv\,du,
        \\
        I_{j,C}
        &:=
        \iint_{D_j}
        (t-u)^{\alpha-1}(s-v)^{\alpha-1}
        e^{-(\lambda_0+\lambda_1)|u-v|}
        \,dv\,du,
        \\
        I_{j,D}
        &:=
        \iint_{D_j}
        (t-u)^{\alpha-1}(s-v)^{\alpha-1}
        \,dv\,du.
    \end{aligned}
    \label{eq:rl-telegraph-integral-contributions}
\end{equation}
Substituting \eqref{eq:signal-second-moment-min-max}
into \eqref{eq:rl-telegraph-mixed-moment-integral}
therefore gives
\begin{equation}
    \begin{aligned}
        &\mathbb{E}\bigl[X_1^\alpha(s)X_1^\alpha(t)\bigr]
        \\
        &\quad=
        \frac{1}{\Gamma(\alpha)^2}
        \Bigg\{
            \frac{2\lambda_0(\lambda_0-\lambda_1)}
                 {(\lambda_0+\lambda_1)^2}
            \sum_{j=1}^3
            \bigl(I_{j,A}-I_{j,B}\bigr)
        \\
        &\qquad\qquad+
            \frac{4\lambda_0\lambda_1}
                 {(\lambda_0+\lambda_1)^2}
            \sum_{j=1}^3 I_{j,C}
            +
            \frac{(\lambda_0-\lambda_1)^2}
                 {(\lambda_0+\lambda_1)^2}
            \sum_{j=1}^3 I_{j,D}
        \Bigg\}.
    \end{aligned}
    \label{eq:rl-telegraph-mixed-moment-decomposition}
\end{equation}

The twelve integrals in
\eqref{eq:rl-telegraph-integral-contributions}
are evaluated individually in
Appendix~\ref{app:mixed-moment-calculation}.
Substituting their expressions into
\eqref{eq:rl-telegraph-mixed-moment-decomposition}
and collecting terms yields
\eqref{eq:app-mixed-moment-before-reduction}.
In particular, the terms involving $\phi_1$ appear
in the combination
\[
    \begin{aligned}
        &-2\phi_1\!\left(
            1,-\alpha;\alpha+1;
            \frac{s}{t},-(\lambda_0+\lambda_1)s
        \right)
        \\
        &\quad-
        \frac{2\alpha s}{(\alpha+1)t}
        \phi_1\!\left(
            1,1-\alpha;\alpha+2;
            \frac{s}{t},-(\lambda_0+\lambda_1)s
        \right).
    \end{aligned}
\]
Applying \eqref{eq:app-phi1-identity} with
$x=s/t$ and $z=-(\lambda_0+\lambda_1)s$ reduces
this combination to
\[
    -2+
    \frac{2(\lambda_0+\lambda_1)s}{\alpha+1}
    \phi_1\!\left(
        1,-\alpha;\alpha+2;
        \frac{s}{t},-(\lambda_0+\lambda_1)s
    \right).
\]
Inserting this expression into
\eqref{eq:app-mixed-moment-before-reduction}
and using $\Gamma(\alpha+1)=\alpha\Gamma(\alpha)$
gives \eqref{eq:rl-telegraph-mixed-moment}.

The calculations in
Appendix~\ref{app:mixed-moment-calculation}
also apply when $s=t$, and
\eqref{eq:app-phi1-identity} is valid at $x=1$.
Finally, the case $s=0$ follows from
$X_1^\alpha(0)=0$.
\end{proof}

Combining the mixed second moment in
\eqref{eq:rl-telegraph-mixed-moment} with the mean in
\eqref{eq:rl-telegraph-mean}, we obtain the following
explicit expression for the covariance.

\begin{theorem}
\label{thm:rl-telegraph-covariance}
Let $\alpha>0$. For $0<s\leq t$, the covariance of
the Riemann-Liouville integrated telegraph process
$X_1^\alpha$ is given by
\begin{equation}
    \begin{aligned}
        &\operatorname{Cov}\bigl(
            X_1^\alpha(s),X_1^\alpha(t)
        \bigr)
        \\
        &=
        \frac{4\lambda_0s^\alpha t^\alpha}
             {\Gamma(\alpha+1)^2(\lambda_0+\lambda_1)^2}
        \Bigg\{
        (\lambda_0-\lambda_1)
        \Bigg[
            {}_1F_1\!\left(
                1;\alpha+1;-(\lambda_0+\lambda_1)s
            \right)
        \\
        &\qquad+
            {}_1F_1\!\left(
                1;\alpha+1;-(\lambda_0+\lambda_1)t
            \right)
            -1
        \\
        &\qquad+
            \frac{(\lambda_0+\lambda_1)s}{\alpha+1}
            \phi_1\!\left(
                1,-\alpha;\alpha+2;
                \frac{s}{t},-(\lambda_0+\lambda_1)s
            \right)
        \Bigg]
        \\
        &\qquad-
        \frac{\alpha\lambda_1s}{(\alpha+1)t}
        \Bigg[
            \Xi_1\!\left(
                1,1,1-\alpha;\alpha+2;
                \frac{s}{t},(\lambda_0+\lambda_1)s
            \right)
        \\
        &\hspace{43mm}
            -
            \Xi_1\!\left(
                1,1,1-\alpha;\alpha+2;
                \frac{s}{t},-(\lambda_0+\lambda_1)s
            \right)
        \Bigg]
        \\
        &\qquad+
        {}_1F_1\!\left(
            1;\alpha+1;-(\lambda_0+\lambda_1)t
        \right)
        \Bigg[
            \lambda_1\,{}_1F_1\!\left(
                1;\alpha+1;(\lambda_0+\lambda_1)s
            \right)
        \\
        &\hspace{53mm}
            -
            \lambda_0\,{}_1F_1\!\left(
                1;\alpha+1;-(\lambda_0+\lambda_1)s
            \right)
        \Bigg]
        \Bigg\}.
    \end{aligned}
    \label{eq:rl-telegraph-covariance}
\end{equation}
At $s=t$, the functions $\phi_1$ and $\Xi_1$ are
understood through the same continuous extensions
used in Theorem~\ref{thm:rl-telegraph-mixed-moment}.
For $s=0$, the covariance is zero.
\end{theorem}

\begin{proof}
For $0<s\leq t$, we have
\[
    \operatorname{Cov}\bigl(
        X_1^\alpha(s),X_1^\alpha(t)
    \bigr)
    =
    \mathbb{E}\bigl[X_1^\alpha(s)X_1^\alpha(t)\bigr]
    -
    \mathbb{E}\bigl[X_1^\alpha(s)\bigr]
    \mathbb{E}\bigl[X_1^\alpha(t)\bigr].
\]
By \eqref{eq:rl-telegraph-mean}, the product of
the means is
\[
    \begin{aligned}
        &\mathbb{E}\bigl[X_1^\alpha(s)\bigr]
        \mathbb{E}\bigl[X_1^\alpha(t)\bigr]
        \\
        &=
        \frac{s^\alpha t^\alpha}
             {\Gamma(\alpha+1)^2(\lambda_0+\lambda_1)^2}
        \Bigg\{
            (\lambda_0-\lambda_1)^2
        \\
        &\qquad-
            2\lambda_0(\lambda_0-\lambda_1)
            \Bigg[
                {}_1F_1\!\left(
                    1;\alpha+1;-(\lambda_0+\lambda_1)s
                \right)
                +
                {}_1F_1\!\left(
                    1;\alpha+1;-(\lambda_0+\lambda_1)t
                \right)
            \Bigg]
        \\
        &\qquad+
            4\lambda_0^2
            \,{}_1F_1\!\left(
                1;\alpha+1;-(\lambda_0+\lambda_1)s
            \right)
            {}_1F_1\!\left(
                1;\alpha+1;-(\lambda_0+\lambda_1)t
            \right)
        \Bigg\}.
    \end{aligned}
\]
Subtracting this expression from
\eqref{eq:rl-telegraph-mixed-moment}
cancels the terms $(\lambda_0-\lambda_1)^2$.
Collecting the remaining terms and factoring out
$4\lambda_0$ gives
\eqref{eq:rl-telegraph-covariance}.
The case $s=0$ follows from $X_1^\alpha(0)=0$.
\end{proof}

For $0<\alpha\leq1$, an integral representation of the covariance in
\eqref{eq:rl-telegraph-covariance} follows from
Theorem~5.7 of L\'opez-Alfonso and Ratanov~\cite{LopezAlfonsoRatanov2026}.
In their notation, our setting corresponds to $\beta=x=0$, $c_0=1$,
$c_1=-1$ and $\varepsilon(0)=0$.
Formula~\eqref{eq:rl-telegraph-covariance} expresses the covariance
in terms of the Humbert functions $\phi_1$ and $\Xi_1$ for every $\alpha>0$.

\section{Variance}
\label{sec:rl-telegraph-variance}

We first derive an exact expression for the variance of $X_1^\alpha(t)$
and then study its large-time behavior for $0<\alpha<1$.

\subsection{Exact expression}
\label{subsec:rl-telegraph-variance-exact}

Setting $s=t$ in \eqref{eq:rl-telegraph-covariance} and using
\eqref{eq:app-phi1-alpha-boundary} and \eqref{eq:app-xi1-alpha-boundary}
to reduce the Humbert functions yields the following expression.

\begin{corollary}
\label{cor:rl-telegraph-variance}
For every $\alpha>0$ and $t\geq0$,
\begin{equation}
    \begin{aligned}
        \operatorname{Var}\bigl(X_1^\alpha(t)\bigr)
        &=
        \frac{4\lambda_0t^{2\alpha}}
             {\Gamma(\alpha+1)^2(\lambda_0+\lambda_1)^2}
        \Bigg\{
            \lambda_1\,{}_2F_2\!\left(
                1,2\alpha;\alpha+1,2\alpha+1;
                -(\lambda_0+\lambda_1)t
            \right)
        \\
        &\quad+
        (\lambda_0-\lambda_1)
        \Bigg[
            2\,{}_1F_1\!\left(
                1;\alpha+1;-(\lambda_0+\lambda_1)t
            \right)
        \\
        &\hspace{38mm}
            -
            {}_1F_1\!\left(
                1;2\alpha+1;-(\lambda_0+\lambda_1)t
            \right)
        \Bigg]
        \\
        &\quad-
        \lambda_0
        \left[
            {}_1F_1\!\left(
                1;\alpha+1;-(\lambda_0+\lambda_1)t
            \right)
        \right]^2
        \Bigg\}.
    \end{aligned}
    \label{eq:rl-telegraph-variance}
\end{equation}
Here \({}_2F_2\) denotes the generalized hypergeometric function
defined by the series in Appendix~\ref{app:special-functions}
with $p=q=2$.
\end{corollary}

\begin{proof}
Let $t>0$. Taking $s=t$ in
\eqref{eq:rl-telegraph-covariance}, we obtain
\begin{equation}
    \begin{aligned}
        \operatorname{Var}\bigl(X_1^\alpha(t)\bigr)
        &=
        \frac{4\lambda_0t^{2\alpha}}
             {\Gamma(\alpha+1)^2(\lambda_0+\lambda_1)^2}
        \Bigg\{
        (\lambda_0-\lambda_1)
        \Bigg[
            2\,{}_1F_1\!\left(
                1;\alpha+1;-(\lambda_0+\lambda_1)t
            \right)-1
        \\
        &\qquad+
            \frac{(\lambda_0+\lambda_1)t}{\alpha+1}
            \phi_1\!\left(
                1,-\alpha;\alpha+2;
                1,-(\lambda_0+\lambda_1)t
            \right)
        \Bigg]
        \\
        &\quad-
        \frac{\alpha\lambda_1}{\alpha+1}
        \Bigg[
            \Xi_1\!\left(
                1,1,1-\alpha;\alpha+2;
                1,(\lambda_0+\lambda_1)t
            \right)
        \\
        &\hspace{43mm}
            -
            \Xi_1\!\left(
                1,1,1-\alpha;\alpha+2;
                1,-(\lambda_0+\lambda_1)t
            \right)
        \Bigg]
        \\
        &\quad+
        \lambda_1
        \,{}_1F_1\!\left(
            1;\alpha+1;-(\lambda_0+\lambda_1)t
        \right)
        {}_1F_1\!\left(
            1;\alpha+1;(\lambda_0+\lambda_1)t
        \right)
        \\
        &\quad-
        \lambda_0
        \left[
            {}_1F_1\!\left(
                1;\alpha+1;-(\lambda_0+\lambda_1)t
            \right)
        \right]^2
        \Bigg\}.
    \end{aligned}
    \label{eq:rl-telegraph-variance-before-reduction}
\end{equation}

We first simplify the term involving $\phi_1$.
By \eqref{eq:app-phi1-alpha-boundary},
\[
    \begin{aligned}
        &\phi_1\!\left(
            1,-\alpha;\alpha+2;
            1,-(\lambda_0+\lambda_1)t
        \right)
        \\
        &\quad=
        \frac{\alpha+1}{2\alpha+1}
        {}_1F_1\!\left(
            1;2\alpha+2;-(\lambda_0+\lambda_1)t
        \right).
    \end{aligned}
\]
Applying \eqref{eq:app-kummer-contiguous} with
$b=2\alpha+1$ and $z=-(\lambda_0+\lambda_1)t$,
we obtain
\begin{equation}
    \begin{aligned}
        &\frac{(\lambda_0+\lambda_1)t}{\alpha+1}
        \phi_1\!\left(
            1,-\alpha;\alpha+2;
            1,-(\lambda_0+\lambda_1)t
        \right)
        \\
        &\quad=
        1-
        {}_1F_1\!\left(
            1;2\alpha+1;-(\lambda_0+\lambda_1)t
        \right).
    \end{aligned}
    \label{eq:rl-telegraph-variance-phi1-reduction}
\end{equation}
Consequently, the expression multiplying
$\lambda_0-\lambda_1$ in
\eqref{eq:rl-telegraph-variance-before-reduction}
reduces to
\[
    2\,{}_1F_1\!\left(
        1;\alpha+1;-(\lambda_0+\lambda_1)t
    \right)
    -
    {}_1F_1\!\left(
        1;2\alpha+1;-(\lambda_0+\lambda_1)t
    \right).
\]

We next simplify the terms involving $\Xi_1$.
By \eqref{eq:app-xi1-alpha-boundary},
\[
    \begin{aligned}
        &\Xi_1\!\left(
            1,1,1-\alpha;\alpha+2;
            1,\pm(\lambda_0+\lambda_1)t
        \right)
        \\
        &\quad=
        \frac{\alpha+1}{2\alpha}
        {}_2F_2\!\left(
            1,2\alpha;\alpha+1,2\alpha+1;
            \pm(\lambda_0+\lambda_1)t
        \right).
    \end{aligned}
\]
Their contribution inside the braces in
\eqref{eq:rl-telegraph-variance-before-reduction}
therefore becomes
\[
    \begin{aligned}
        -\frac{\lambda_1}{2}
        \Bigg[
            &{}_2F_2\!\left(
                1,2\alpha;\alpha+1,2\alpha+1;
                (\lambda_0+\lambda_1)t
            \right)
        \\
            &-
            {}_2F_2\!\left(
                1,2\alpha;\alpha+1,2\alpha+1;
                -(\lambda_0+\lambda_1)t
            \right)
        \Bigg].
    \end{aligned}
\]

Finally, \eqref{eq:app-kummer-product} gives
\[
    \begin{aligned}
        &{}_1F_1\!\left(
            1;\alpha+1;-(\lambda_0+\lambda_1)t
        \right)
        {}_1F_1\!\left(
            1;\alpha+1;(\lambda_0+\lambda_1)t
        \right)
        \\
        &\quad=
        \frac12
        \Bigg[
            {}_2F_2\!\left(
                1,2\alpha;\alpha+1,2\alpha+1;
                (\lambda_0+\lambda_1)t
            \right)
        \\
        &\hspace{25mm}
            +
            {}_2F_2\!\left(
                1,2\alpha;\alpha+1,2\alpha+1;
                -(\lambda_0+\lambda_1)t
            \right)
        \Bigg].
    \end{aligned}
\]
When we multiply this identity by $\lambda_1$ and add the
contribution from $\Xi_1$, the terms with positive argument
cancel, leaving
\[
    \lambda_1\,{}_2F_2\!\left(
        1,2\alpha;\alpha+1,2\alpha+1;
        -(\lambda_0+\lambda_1)t
    \right).
\]
Together with
\eqref{eq:rl-telegraph-variance-phi1-reduction},
this reduces
\eqref{eq:rl-telegraph-variance-before-reduction}
to \eqref{eq:rl-telegraph-variance}.
The case $t=0$ follows from $X_1^\alpha(0)=0$.
\end{proof}

For $0<\alpha\leq1$, \eqref{eq:rl-telegraph-variance}
agrees with the variance obtained from Ratanov~\cite{ratanov5192391note}
by subtracting the square of the mean in Eq.~(14) from the second
moment in Eq.~(16), with $c_0=1$ and $c_1=-1$. The equivalence follows from the Kummer
transformation \eqref{eq:app-kummer-transformation}
and the integral representation
\eqref{eq:app-2f2-alpha-integral}.
The derivation above applies to every $\alpha>0$
and obtains the variance directly from the
two-time covariance formula
\eqref{eq:rl-telegraph-covariance}.

\subsection{Large-time asymptotics}
\label{subsec:rl-telegraph-variance-asymptotics}

We now study the large-time behavior of the variance
for $0<\alpha<1$. Starting from
\eqref{eq:rl-telegraph-variance}, we distinguish the
regimes $0<\alpha<1/2$, $\alpha=1/2$, and
$1/2<\alpha<1$. We first establish two limits for the
Kummer function that will be used to determine the
contribution of the ${}_1F_1$ terms.

\begin{lemma}
\label{lem:kummer-large-argument}
For every $\beta>0$,
\begin{equation}
    \lim_{x\to+\infty}
    x\,{}_1F_1(1;\beta+1;-x)
    =
    \beta,
    \label{eq:kummer-first-order-limit}
\end{equation}
and
\begin{equation}
    \lim_{x\to+\infty}
    x^2
    \left[
        {}_1F_1(1;\beta+1;-x)-\frac{\beta}{x}
    \right]
    =
    \beta(1-\beta).
    \label{eq:kummer-second-order-limit}
\end{equation}
\end{lemma}

\begin{proof}
By \eqref{eq:app-kummer-integral}, for $\beta>0$
and $x>0$,
\[
    {}_1F_1(1;\beta+1;-x)
    =
    \beta\int_0^1 e^{-xu}(1-u)^{\beta-1}\,du.
\]
Setting first $v=1-u$ and then $y=xv$, we obtain
\[
    {}_1F_1(1;\beta+1;-x)
    =
    \beta e^{-x}x^{-\beta}
    \int_0^x e^y y^{\beta-1}\,dy.
\]
Consequently,
\begin{equation}
    x\,{}_1F_1(1;\beta+1;-x)
    =
    \beta
    \frac{\displaystyle\int_0^x e^y y^{\beta-1}\,dy}
         {e^x x^{\beta-1}}.
    \label{eq:kummer-integral-rescaled}
\end{equation}
Both the numerator and the denominator tend to
$+\infty$. Indeed, $e^y y^{\beta-1}\to+\infty$,
so the integral in the numerator diverges.
Applying l'H\^opital's rule gives
\[
    \begin{aligned}
        \lim_{x\to+\infty}
        x\,{}_1F_1(1;\beta+1;-x)
        &=
        \beta\lim_{x\to+\infty}
        \frac{e^x x^{\beta-1}}
             {e^x x^{\beta-1}
              +(\beta-1)e^x x^{\beta-2}}
        \\
        &=
        \beta\lim_{x\to+\infty}
        \frac{1}{1+(\beta-1)/x}
        =
        \beta,
    \end{aligned}
\]
which proves \eqref{eq:kummer-first-order-limit}.

To prove \eqref{eq:kummer-second-order-limit},
we use \eqref{eq:kummer-integral-rescaled} to write
\begin{equation}
    x^2
    \left[
        {}_1F_1(1;\beta+1;-x)-\frac{\beta}{x}
    \right]
    =
    \beta
    \frac{\displaystyle
        \int_0^x e^y y^{\beta-1}\,dy-e^x x^{\beta-1}}
         {e^x x^{\beta-2}}.
    \label{eq:kummer-second-order-ratio}
\end{equation}
If $\beta=1$, the numerator equals
\[
    \int_0^x e^y\,dy-e^x=-1.
\]
Hence
\[
    x^2
    \left[
        {}_1F_1(1;2;-x)-\frac1x
    \right]
    =
    -xe^{-x}\longrightarrow0,
\]
as required.

Suppose now that $\beta\neq1$.
To justify l'H\^opital's rule, we first show that
the numerator in \eqref{eq:kummer-second-order-ratio}
diverges in absolute value. For $x>0$,
\[
    \frac{d}{dx}
    \left[
        \int_0^x e^y y^{\beta-1}\,dy-e^x x^{\beta-1}
    \right]
    =
    (1-\beta)e^x x^{\beta-2}.
\]
Fixing $x_0>0$ and integrating this identity, we obtain,
for $x\geq x_0$,
\[
    \begin{aligned}
        \int_0^x e^y y^{\beta-1}\,dy-e^x x^{\beta-1}
        &=
        \int_0^{x_0} e^y y^{\beta-1}\,dy
        -
        e^{x_0}x_0^{\beta-1}
        \\
        &\quad+
        (1-\beta)\int_{x_0}^x e^y y^{\beta-2}\,dy.
    \end{aligned}
\]
Since $e^y y^{\beta-2}\to+\infty$, the last integral
diverges to $+\infty$. Therefore,
\[
    \int_0^x e^y y^{\beta-1}\,dy-e^x x^{\beta-1}
    \longrightarrow
    \begin{cases}
        +\infty, & 0<\beta<1,\\
        -\infty, & \beta>1.
    \end{cases}
\]
The denominator $e^x x^{\beta-2}$ also tends to
$+\infty$. Applying l'H\^opital's rule to
\eqref{eq:kummer-second-order-ratio} thus yields
\[
    \begin{aligned}
        &\lim_{x\to+\infty}
        x^2
        \left[
            {}_1F_1(1;\beta+1;-x)-\frac{\beta}{x}
        \right]
        \\
        &\quad=
        \beta\lim_{x\to+\infty}
        \frac{(1-\beta)e^x x^{\beta-2}}
             {e^x x^{\beta-2}
              +(\beta-2)e^x x^{\beta-3}}
        \\
        &\quad=
        \beta(1-\beta)
        \lim_{x\to+\infty}
        \frac{1}{1+(\beta-2)/x}
        =
        \beta(1-\beta).
    \end{aligned}
\]
This proves \eqref{eq:kummer-second-order-limit}.
\end{proof}

The following theorem describes the three asymptotic
regimes of the variance, with a transition at $\alpha=1/2$.

\begin{theorem}
\label{thm:rl-telegraph-variance-asymptotics}
Let $0<\alpha<1$.
If $0<\alpha<1/2$, then
\begin{equation}
    \lim_{t\to+\infty}
    \operatorname{Var}\bigl(X_1^\alpha(t)\bigr)
    =
    \frac{4\lambda_0\lambda_1}
         {(\lambda_0+\lambda_1)^{2\alpha+2}
          \cos(\pi\alpha)}.
    \label{eq:variance-asymptotics-subcritical}
\end{equation}
If $\alpha=1/2$, then
\begin{equation}
    \lim_{t\to+\infty}
    \frac{\operatorname{Var}\bigl(X_1^{1/2}(t)\bigr)}
         {\log t}
    =
    \frac{8\lambda_0\lambda_1}
         {\pi(\lambda_0+\lambda_1)^3}.
    \label{eq:variance-asymptotics-critical}
\end{equation}
If $1/2<\alpha<1$, then
\begin{equation}
    \lim_{t\to+\infty}
    \frac{\operatorname{Var}\bigl(X_1^\alpha(t)\bigr)}
         {t^{2\alpha-1}}
    =
    \frac{8\lambda_0\lambda_1}
         {\Gamma(\alpha)^2(\lambda_0+\lambda_1)^3
          (2\alpha-1)}.
    \label{eq:variance-asymptotics-supercritical}
\end{equation}
\end{theorem}

\begin{proof}
Starting from \eqref{eq:rl-telegraph-variance},
we first determine the contribution of the terms
involving ${}_1F_1$.

Applying \eqref{eq:kummer-second-order-limit} with
$\beta=\alpha$ and $\beta=2\alpha$, respectively, gives
\[
    \begin{aligned}
        &\lim_{t\to+\infty}
        \bigl((\lambda_0+\lambda_1)t\bigr)^2
        \left[
            {}_1F_1\!\left(
                1;\alpha+1;-(\lambda_0+\lambda_1)t
            \right)
            -
            \frac{\alpha}{(\lambda_0+\lambda_1)t}
        \right]
        =
        \alpha(1-\alpha),
        \\
        &\lim_{t\to+\infty}
        \bigl((\lambda_0+\lambda_1)t\bigr)^2
        \left[
            {}_1F_1\!\left(
                1;2\alpha+1;-(\lambda_0+\lambda_1)t
            \right)
            -
            \frac{2\alpha}{(\lambda_0+\lambda_1)t}
        \right]
        =
        2\alpha(1-2\alpha).
    \end{aligned}
\]
The first-order terms cancel in the difference, so
\[
    \begin{aligned}
        &\lim_{t\to+\infty}
        \bigl((\lambda_0+\lambda_1)t\bigr)^2
        \Bigg[
            2\,{}_1F_1\!\left(
                1;\alpha+1;-(\lambda_0+\lambda_1)t
            \right)
        \\
        &\hspace{48mm}
            -
            {}_1F_1\!\left(
                1;2\alpha+1;-(\lambda_0+\lambda_1)t
            \right)
        \Bigg]
        \\
        &\quad=
        2\alpha(1-\alpha)-2\alpha(1-2\alpha)
        =
        2\alpha^2.
    \end{aligned}
\]
Moreover, \eqref{eq:kummer-first-order-limit}
with $\beta=\alpha$ yields
\[
    \lim_{t\to+\infty}
    \bigl((\lambda_0+\lambda_1)t\bigr)^2
    \left[
        {}_1F_1\!\left(
            1;\alpha+1;-(\lambda_0+\lambda_1)t
        \right)
    \right]^2
    =
    \alpha^2.
\]
Combining these limits, we obtain
\begin{equation}
    \begin{aligned}
        &\lim_{t\to+\infty}
        \bigl((\lambda_0+\lambda_1)t\bigr)^2
        \Bigg\{
            (\lambda_0-\lambda_1)
            \Bigg[
                2\,{}_1F_1\!\left(
                    1;\alpha+1;-(\lambda_0+\lambda_1)t
                \right)
        \\
        &\hspace{48mm}
                -
                {}_1F_1\!\left(
                    1;2\alpha+1;-(\lambda_0+\lambda_1)t
                \right)
            \Bigg]
        \\
        &\hspace{25mm}
            -
            \lambda_0
            \left[
                {}_1F_1\!\left(
                    1;\alpha+1;-(\lambda_0+\lambda_1)t
                \right)
            \right]^2
        \Bigg\}
        \\
        &\quad=
        2\alpha^2(\lambda_0-\lambda_1)-\lambda_0\alpha^2
        =
        \alpha^2(\lambda_0-2\lambda_1).
    \end{aligned}
    \label{eq:variance-kummer-remainder-limit}
\end{equation}
Let $R_\alpha(t)$ denote the contribution of the
\({}_1F_1\) terms to the variance, including the prefactor
in \eqref{eq:rl-telegraph-variance}. Since the limit in
\eqref{eq:variance-kummer-remainder-limit} is finite, there
exists a constant $C>0$ such that
$|R_\alpha(t)|\leq C t^{2\alpha-2}$ for all sufficiently large $t$.
Thus $R_\alpha(t)\to0$ as $t\to+\infty$ for every $0<\alpha<1$.

We now consider the ${}_2F_2$ term.
By \eqref{eq:app-2f2-alpha-integral}, with the change
of variable $u=(\lambda_0+\lambda_1)tv$,
\begin{equation}
    \begin{aligned}
        &{}_2F_2\!\left(
            1,2\alpha;\alpha+1,2\alpha+1;
            -(\lambda_0+\lambda_1)t
        \right)
        \\
        &\quad=
        2\alpha\bigl((\lambda_0+\lambda_1)t\bigr)^{-2\alpha}
        \int_0^{(\lambda_0+\lambda_1)t}
        u^{2\alpha-1}
        {}_1F_1(1;\alpha+1;-u)\,du.
    \end{aligned}
    \label{eq:variance-2f2-rescaled-integral}
\end{equation}
We distinguish the three regimes.

\medskip
\noindent
\textit{Case $0<\alpha<1/2$.}
Using \eqref{eq:app-kummer-integral} and Tonelli's
theorem, since the integrand is nonnegative, we obtain
\[
    \begin{aligned}
        &\int_0^\infty
        u^{2\alpha-1}{}_1F_1(1;\alpha+1;-u)\,du
        \\
        &\quad=
        \alpha\int_0^\infty\int_0^1
        u^{2\alpha-1}e^{-uv}(1-v)^{\alpha-1}\,dv\,du
        \\
        &\quad=
        \alpha\int_0^1
        (1-v)^{\alpha-1}
        \left[
            \int_0^\infty u^{2\alpha-1}e^{-uv}\,du
        \right]dv
        \\
        &\quad=
        \alpha\Gamma(2\alpha)
        \int_0^1 v^{-2\alpha}(1-v)^{\alpha-1}\,dv
        \\
        &\quad=
        \alpha\Gamma(2\alpha)B(1-2\alpha,\alpha).
    \end{aligned}
\]
Here \(B\) denotes the beta function defined in Appendix~\ref{app:special-functions}.
The last integral is finite because $1-2\alpha>0$
and $\alpha>0$. Hence, by monotone convergence
and \eqref{eq:variance-2f2-rescaled-integral},
\[
    \begin{aligned}
        &\lim_{t\to+\infty}
        \bigl((\lambda_0+\lambda_1)t\bigr)^{2\alpha}
        {}_2F_2\!\left(
            1,2\alpha;\alpha+1,2\alpha+1;
            -(\lambda_0+\lambda_1)t
        \right)
        \\
        &\quad=
        2\alpha^2
        \frac{\Gamma(2\alpha)\Gamma(1-2\alpha)
              \Gamma(\alpha)}
             {\Gamma(1-\alpha)}.
    \end{aligned}
\]
Using the reflection identities
\[
    \Gamma(2\alpha)\Gamma(1-2\alpha)
    =
    \frac{\pi}{\sin(2\pi\alpha)},
    \qquad
    \Gamma(\alpha)\Gamma(1-\alpha)
    =
    \frac{\pi}{\sin(\pi\alpha)},
\]
together with
$\sin(2\pi\alpha)=2\sin(\pi\alpha)\cos(\pi\alpha)$
and $\Gamma(\alpha+1)=\alpha\Gamma(\alpha)$,
we simplify this limit to
\[
    \frac{\Gamma(\alpha+1)^2}{\cos(\pi\alpha)}.
\]
Substituting into \eqref{eq:rl-telegraph-variance}
and using \eqref{eq:variance-kummer-remainder-limit}
gives
\[
    \lim_{t\to+\infty}
    \operatorname{Var}\bigl(X_1^\alpha(t)\bigr)
    =
    \frac{4\lambda_0\lambda_1}
         {(\lambda_0+\lambda_1)^{2\alpha+2}
          \cos(\pi\alpha)},
\]
which proves \eqref{eq:variance-asymptotics-subcritical}.

\medskip
\noindent
\textit{Case $\alpha=1/2$.}
By \eqref{eq:variance-2f2-rescaled-integral},
\[
    \begin{aligned}
        &{}_2F_2\!\left(
            1,1;\frac32,2;-(\lambda_0+\lambda_1)t
        \right)
        \\
        &\quad=
        \frac{1}{(\lambda_0+\lambda_1)t}
        \int_0^{(\lambda_0+\lambda_1)t}
        {}_1F_1\!\left(1;\frac32;-u\right)\,du.
    \end{aligned}
\]
From \eqref{eq:kummer-first-order-limit}
with $\beta=1/2$,
\[
    \lim_{u\to+\infty}
    u\,{}_1F_1\!\left(1;\frac32;-u\right)
    =
    \frac12.
\]
In particular, for sufficiently large $u$,
\[
    {}_1F_1\!\left(1;\frac32;-u\right)
    \geq\frac{1}{4u},
\]
so its integral over $[0,x]$ diverges as $x\to+\infty$.
Applying l'H\^opital's rule therefore gives
\[
    \begin{aligned}
        \lim_{x\to+\infty}
        \frac{\displaystyle
            \int_0^x{}_1F_1\!\left(1;\frac32;-u\right)\,du}
             {\log x}
        &=
        \lim_{x\to+\infty}
        x\,{}_1F_1\!\left(1;\frac32;-x\right)
        =
        \frac12.
    \end{aligned}
\]
Since
\[
    \frac{\log((\lambda_0+\lambda_1)t)}{\log t}
    \longrightarrow1,
\]
we obtain
\[
    \lim_{t\to+\infty}
    \frac{t}{\log t}
    {}_2F_2\!\left(
        1,1;\frac32,2;-(\lambda_0+\lambda_1)t
    \right)
    =
    \frac{1}{2(\lambda_0+\lambda_1)}.
\]
For all sufficiently large $t$, the bound following
\eqref{eq:variance-kummer-remainder-limit} gives
$|R_{1/2}(t)|/\log t\leq C/(t\log t)$.
Hence $R_{1/2}(t)/\log t\to0$ as $t\to+\infty$.
Using $\Gamma(3/2)^2=\pi/4$, we conclude that
\[
    \begin{aligned}
        \lim_{t\to+\infty}
        \frac{\operatorname{Var}\bigl(X_1^{1/2}(t)\bigr)}
             {\log t}
        &=
        \frac{4\lambda_0\lambda_1}
             {\Gamma(3/2)^2(\lambda_0+\lambda_1)^2}
        \frac{1}{2(\lambda_0+\lambda_1)}
        \\
        &=
        \frac{8\lambda_0\lambda_1}
             {\pi(\lambda_0+\lambda_1)^3},
    \end{aligned}
\]
proving \eqref{eq:variance-asymptotics-critical}.

\medskip
\noindent
\textit{Case $1/2<\alpha<1$.}
By \eqref{eq:kummer-first-order-limit},
\[
    \lim_{u\to+\infty}
    u\,{}_1F_1(1;\alpha+1;-u)=\alpha.
\]
Thus, for sufficiently large $u$,
\[
    u^{2\alpha-1}{}_1F_1(1;\alpha+1;-u)
    \geq
    \frac{\alpha}{2}u^{2\alpha-2}.
\]
Since $2\alpha-2>-1$, the integral
\[
    \int_0^x
    u^{2\alpha-1}{}_1F_1(1;\alpha+1;-u)\,du
\]
diverges to $+\infty$.
Applying l'H\^opital's rule gives
\[
    \begin{aligned}
        &\lim_{x\to+\infty}
        \frac{\displaystyle
            \int_0^x
            u^{2\alpha-1}{}_1F_1(1;\alpha+1;-u)\,du}
             {x^{2\alpha-1}}
        \\
        &\quad=
        \lim_{x\to+\infty}
        \frac{x^{2\alpha-1}{}_1F_1(1;\alpha+1;-x)}
             {(2\alpha-1)x^{2\alpha-2}}
        =
        \frac{\alpha}{2\alpha-1}.
    \end{aligned}
\]
Consequently, \eqref{eq:variance-2f2-rescaled-integral}
yields
\[
    \begin{aligned}
        &\lim_{t\to+\infty}
        t\,{}_2F_2\!\left(
            1,2\alpha;\alpha+1,2\alpha+1;
            -(\lambda_0+\lambda_1)t
        \right)
        \\
        &\quad=
        \frac{2\alpha^2}
             {(\lambda_0+\lambda_1)(2\alpha-1)}.
    \end{aligned}
\]
By the bound following \eqref{eq:variance-kummer-remainder-limit},
$|R_\alpha(t)|/t^{2\alpha-1}\leq C/t$ for all sufficiently large $t$.
Hence $R_\alpha(t)/t^{2\alpha-1}\to0$ as $t\to+\infty$.
Substituting into \eqref{eq:rl-telegraph-variance},
we obtain
\[
    \begin{aligned}
        \lim_{t\to+\infty}
        \frac{\operatorname{Var}\bigl(X_1^\alpha(t)\bigr)}
             {t^{2\alpha-1}}
        &=
        \frac{4\lambda_0\lambda_1}
             {\Gamma(\alpha+1)^2(\lambda_0+\lambda_1)^2}
        \frac{2\alpha^2}
             {(\lambda_0+\lambda_1)(2\alpha-1)}
        \\
        &=
        \frac{8\lambda_0\lambda_1}
             {\Gamma(\alpha)^2(\lambda_0+\lambda_1)^3
              (2\alpha-1)},
    \end{aligned}
\]
where we used $\Gamma(\alpha+1)=\alpha\Gamma(\alpha)$.
This proves \eqref{eq:variance-asymptotics-supercritical}
and completes the proof.
\end{proof}

For $\lambda_0=\lambda_1=\lambda$, the variance asymptotics in
Theorem~\ref{thm:rl-telegraph-variance-asymptotics} agree in all three
regimes with those of Dean, Majumdar and Schawe~\cite{DeanMajumdarSchawe2021} for $n=\alpha$, $\gamma=\lambda$ and $v_0=1$.
In their model, the two initial signs are equally likely.
Since reversing the initial sign leaves the second moment unchanged
when the rates are equal, their variance coincides with
$\mathbb{E}[(X_1^\alpha(t))^2]$. The difference between the two variances
is thus $\bigl(\mathbb{E}[X_1^\alpha(t)]\bigr)^2$, which tends to zero
for $0<\alpha<1$ by \eqref{eq:rl-telegraph-mean} and
\eqref{eq:kummer-first-order-limit}.

\section{Long-range dependence}

\label{sec:rl-telegraph-lrd}

Throughout this section, we fix $\alpha\in(0,1)$.
For each $s>0$, we study the decay of the correlation between
$X_1^\alpha(s)$ and $X_1^\alpha(t)$ as $t\to+\infty$.
Since the process is nonstationary, we adopt the following
definition of long-range dependence, based on the correlation
limit in Definition~3 of Maheshwari and Vellaisamy~\cite{MaheshwariVellaisamy2016}.

\begin{definition}
\label{def:power-law-dependence}
Let $\{X(t)\}_{t\geq0}$ be a stochastic process with
finite, strictly positive variance for every $t>0$.
Suppose that there exists $d>0$ such that, for every
fixed $s>0$,
\begin{equation}
    \lim_{t\to+\infty}
    t^d\operatorname{Corr}\bigl(X(s),X(t)\bigr)
    =
    c(s),
    \qquad 0<c(s)<\infty.
    \label{eq:power-law-correlation-limit}
\end{equation}
We say that the process exhibits long-range dependence
if $0<d<1$, and short-range dependence if $1<d<2$.
\end{definition}

By \eqref{eq:mean_signal}, $\mathbb E[Y(u)]<1$ for $u>0$.
Hence \eqref{eq:rl-telegraph-definition} gives
$\mathbb E[X_1^\alpha(t)]<t^\alpha/\Gamma(\alpha+1)$ for every $t>0$.
Since $X_1^\alpha(t)=t^\alpha/\Gamma(\alpha+1)$ on $\{T_1\geq t\}$,
\[
    \operatorname{Var}\bigl(X_1^\alpha(t)\bigr)
    \geq
    \mathbb E\!\left[
        \bigl(X_1^\alpha(t)-\mathbb E[X_1^\alpha(t)]\bigr)^2
        \mathbf{1}_{\{T_1\geq t\}}
    \right]
    =e^{-\lambda_0t}
    \left(\frac{t^\alpha}{\Gamma(\alpha+1)}
    -\mathbb E[X_1^\alpha(t)]\right)^2>0.
\]
We write
\begin{equation}
    \rho_\alpha(s,t)
    =
    \frac{
        \operatorname{Cov}\bigl(
            X_1^\alpha(s),X_1^\alpha(t)
        \bigr)
    }{
        \sqrt{
            \operatorname{Var}\bigl(X_1^\alpha(s)\bigr)
            \operatorname{Var}\bigl(X_1^\alpha(t)\bigr)
        }
    },
    \qquad 0<s\leq t.
    \label{eq:rl-telegraph-correlation}
\end{equation}
To determine its large-time behavior, we first derive
the asymptotic behavior of the covariance in
\eqref{eq:rl-telegraph-covariance}.
We then combine this result with
\eqref{eq:variance-asymptotics-subcritical},
\eqref{eq:variance-asymptotics-critical}, and
\eqref{eq:variance-asymptotics-supercritical}.
The critical case $\alpha=1/2$ will be treated separately
because its correlation decay includes a logarithmic
correction.

\begin{theorem}[Asymptotic behavior of the covariance]
\label{thm:rl-telegraph-covariance-asymptotics}
Let $0<\alpha<1$ and fix $s>0$. Then
\begin{equation}
    \lim_{t\to+\infty}
    t^{1-\alpha}
    \operatorname{Cov}\bigl(
        X_1^\alpha(s),X_1^\alpha(t)
    \bigr)
    =
    C_\alpha(s),
    \label{eq:rl-telegraph-covariance-asymptotics}
\end{equation}
where
\begin{equation}
    \begin{aligned}
        C_\alpha(s)
        ={}&
        \frac{4\lambda_0s^{\alpha+1}}
             {\Gamma(\alpha)\Gamma(\alpha+2)
              (\lambda_0+\lambda_1)}
        \Biggl[
            {}_1F_1\bigl(
                1;\alpha+2;-(\lambda_0+\lambda_1)s
            \bigr)
        \\
        &\qquad
            -\frac{(\lambda_0-\lambda_1)s}{\alpha+2}
            {}_1F_1\bigl(
                2;\alpha+3;-(\lambda_0+\lambda_1)s
            \bigr)
        \Biggr].
    \end{aligned}
    \label{eq:rl-telegraph-covariance-asymptotic-constant}
\end{equation}
Moreover, $C_\alpha(s)>0$.
\end{theorem}

\begin{proof}
Fix $s>0$. By \eqref{eq:rl-telegraph-covariance},
after multiplication by $t^{1-\alpha}$, it suffices
to determine the limit of $t$ times the expression
inside braces.

We first consider the term involving $\phi_1$.
By \eqref{eq:app-phi1-kummer-series},
\[
    \phi_1\bigl(
        1,-\alpha;\alpha+2;0,-(\lambda_0+\lambda_1)s
    \bigr)
    =
    {}_1F_1\bigl(
        1;\alpha+2;-(\lambda_0+\lambda_1)s
    \bigr).
\]
Moreover, applying \eqref{eq:app-kummer-contiguous}
with $b=\alpha+1$ and $z=-(\lambda_0+\lambda_1)s$,
we obtain
\[
    {}_1F_1\bigl(
        1;\alpha+1;-(\lambda_0+\lambda_1)s
    \bigr)-1
    =
    -\frac{(\lambda_0+\lambda_1)s}{\alpha+1}
    {}_1F_1\bigl(
        1;\alpha+2;-(\lambda_0+\lambda_1)s
    \bigr).
\]
Consequently,
\[
\begin{aligned}
    &t\Biggl[
        {}_1F_1\bigl(
            1;\alpha+1;-(\lambda_0+\lambda_1)s
        \bigr)
        +{}_1F_1\bigl(
            1;\alpha+1;-(\lambda_0+\lambda_1)t
        \bigr)-1
    \\
    &\qquad\qquad
        +\frac{(\lambda_0+\lambda_1)s}{\alpha+1}
        \phi_1\Bigl(
            1,-\alpha;\alpha+2;
            \frac{s}{t},-(\lambda_0+\lambda_1)s
        \Bigr)
    \Biggr]
    \\
    &=
    t\,{}_1F_1\bigl(
        1;\alpha+1;-(\lambda_0+\lambda_1)t
    \bigr)
    \\
    &\quad
    +\frac{(\lambda_0+\lambda_1)s}{\alpha+1}\,t
    \Biggl[
        \phi_1\Bigl(
            1,-\alpha;\alpha+2;
            \frac{s}{t},-(\lambda_0+\lambda_1)s
        \Bigr)
    \\
    &\hspace{48mm}
        -\phi_1\bigl(
            1,-\alpha;\alpha+2;
            0,-(\lambda_0+\lambda_1)s
        \bigr)
    \Biggr].
\end{aligned}
\]
By \eqref{eq:kummer-first-order-limit}
with $\beta=\alpha$,
\begin{equation}
    \lim_{t\to+\infty}
    t\,{}_1F_1\bigl(
        1;\alpha+1;-(\lambda_0+\lambda_1)t
    \bigr)
    =
    \frac{\alpha}{\lambda_0+\lambda_1}.
    \label{eq:covariance-asymptotics-kummer-limit}
\end{equation}
We next evaluate the difference involving $\phi_1$.
Since $t=s/(s/t)$, we have
\[
\begin{aligned}
    &t\Biggl[
        \phi_1\Bigl(
            1,-\alpha;\alpha+2;
            \frac{s}{t},-(\lambda_0+\lambda_1)s
        \Bigr)
        -\phi_1\bigl(
            1,-\alpha;\alpha+2;
            0,-(\lambda_0+\lambda_1)s
        \bigr)
    \Biggr]
    \\
    &\quad
    =s\,
    \frac{
        \phi_1\Bigl(
            1,-\alpha;\alpha+2;
            \frac{s}{t},-(\lambda_0+\lambda_1)s
        \Bigr)
        -\phi_1\bigl(
            1,-\alpha;\alpha+2;
            0,-(\lambda_0+\lambda_1)s
        \bigr)
    }{s/t}.
\end{aligned}
\]
The quotient on the right-hand side is the difference
quotient with respect to the first variable at zero.
By \eqref{eq:app-phi1-kummer-series}, the function
\[
    x\longmapsto
    \phi_1\bigl(
        1,-\alpha;\alpha+2;
        x,-(\lambda_0+\lambda_1)s
    \bigr)
\]
is analytic for $|x|<1$, and its derivative at zero
is given by the coefficient of $x$ in that series.
Hence,
\[
    \left.
    \frac{\partial}{\partial x}
    \phi_1\bigl(
        1,-\alpha;\alpha+2;
        x,-(\lambda_0+\lambda_1)s
    \bigr)
    \right|_{x=0}
    =
    -\frac{\alpha}{\alpha+2}
    {}_1F_1\bigl(
        2;\alpha+3;-(\lambda_0+\lambda_1)s
    \bigr).
\]
It follows that
\begin{equation}
\begin{aligned}
    &\lim_{t\to+\infty}
    t\Biggl[
        \phi_1\Bigl(
            1,-\alpha;\alpha+2;
            \frac{s}{t},-(\lambda_0+\lambda_1)s
        \Bigr)
    \\
    &\hspace{34mm}
        -\phi_1\bigl(
            1,-\alpha;\alpha+2;
            0,-(\lambda_0+\lambda_1)s
        \bigr)
    \Biggr]
    \\
    &\qquad
    =
    -\frac{\alpha s}{\alpha+2}
    {}_1F_1\bigl(
        2;\alpha+3;-(\lambda_0+\lambda_1)s
    \bigr).
\end{aligned}
\label{eq:covariance-asymptotics-phi1-limit}
\end{equation}
Combining
\eqref{eq:covariance-asymptotics-kummer-limit}
and \eqref{eq:covariance-asymptotics-phi1-limit},
we conclude that the contribution of the first term
inside braces in \eqref{eq:rl-telegraph-covariance},
after multiplication by $t$, converges to
\[
    (\lambda_0-\lambda_1)
    \Biggl[
        \frac{\alpha}{\lambda_0+\lambda_1}
        -\frac{\alpha(\lambda_0+\lambda_1)s^2}
              {(\alpha+1)(\alpha+2)}
        {}_1F_1\bigl(
            2;\alpha+3;-(\lambda_0+\lambda_1)s
        \bigr)
    \Biggr].
\]
We next consider the terms involving $\Xi_1$.
Setting the first variable equal to zero in
\eqref{eq:app-xi1-series} gives
\[
    \Xi_1(1,1,1-\alpha;\alpha+2;0,z)
    =
    {}_1F_1(1;\alpha+2;z).
\]
Since the defining series is analytic in the first
variable for absolute value less than one, continuity
at zero yields
\[
\begin{aligned}
    &\lim_{t\to+\infty}
    t\Biggl\{
        -\frac{\alpha\lambda_1s}{(\alpha+1)t}
        \Biggl[
            \Xi_1\Bigl(
                1,1,1-\alpha;\alpha+2;
                \frac{s}{t},(\lambda_0+\lambda_1)s
            \Bigr)
    \\
    &\hspace{47mm}
            -\Xi_1\Bigl(
                1,1,1-\alpha;\alpha+2;
                \frac{s}{t},-(\lambda_0+\lambda_1)s
            \Bigr)
        \Biggr]
    \Biggr\}
    \\
    &\quad
    =
    -\frac{\alpha\lambda_1s}{\alpha+1}
    \Bigl[
        {}_1F_1\bigl(
            1;\alpha+2;(\lambda_0+\lambda_1)s
        \bigr)
    \\
    &\hspace{47mm}
        -{}_1F_1\bigl(
            1;\alpha+2;-(\lambda_0+\lambda_1)s
        \bigr)
    \Bigr].
\end{aligned}
\]

Finally, by
\eqref{eq:covariance-asymptotics-kummer-limit},
the last term inside braces in
\eqref{eq:rl-telegraph-covariance}, after multiplication
by $t$, converges to
\[
    \frac{\alpha}{\lambda_0+\lambda_1}
    \Bigl[
        \lambda_1\,{}_1F_1\bigl(
            1;\alpha+1;(\lambda_0+\lambda_1)s
        \bigr)
        -\lambda_0\,{}_1F_1\bigl(
            1;\alpha+1;-(\lambda_0+\lambda_1)s
        \bigr)
    \Bigr].
\]
Applying \eqref{eq:app-kummer-contiguous}
with $b=\alpha+1$ and
$z=\pm(\lambda_0+\lambda_1)s$, we obtain
\[
\begin{aligned}
    &\lambda_1\,{}_1F_1\bigl(
        1;\alpha+1;(\lambda_0+\lambda_1)s
    \bigr)
    -\lambda_0\,{}_1F_1\bigl(
        1;\alpha+1;-(\lambda_0+\lambda_1)s
    \bigr)
    \\
    &\quad
    =-(\lambda_0-\lambda_1)
    +\frac{(\lambda_0+\lambda_1)s}{\alpha+1}
    \Bigl[
        \lambda_1\,{}_1F_1\bigl(
            1;\alpha+2;(\lambda_0+\lambda_1)s
        \bigr)
    \\
    &\hspace{57mm}
        +\lambda_0\,{}_1F_1\bigl(
            1;\alpha+2;-(\lambda_0+\lambda_1)s
        \bigr)
    \Bigr].
\end{aligned}
\]
Thus, the contribution of the last term can be written as
\[
\begin{aligned}
    &-\frac{\alpha(\lambda_0-\lambda_1)}
           {\lambda_0+\lambda_1}
    +\frac{\alpha s}{\alpha+1}
    \Bigl[
        \lambda_1\,{}_1F_1\bigl(
            1;\alpha+2;(\lambda_0+\lambda_1)s
        \bigr)
    \\
    &\hspace{48mm}
        +\lambda_0\,{}_1F_1\bigl(
            1;\alpha+2;-(\lambda_0+\lambda_1)s
        \bigr)
    \Bigr].
\end{aligned}
\]

Combining the three contributions, the constant terms
cancel, as do the terms containing
${}_1F_1(1;\alpha+2;(\lambda_0+\lambda_1)s)$.
The terms containing
${}_1F_1(1;\alpha+2;-(\lambda_0+\lambda_1)s)$
have total coefficient
\[
    \frac{\alpha\lambda_1s}{\alpha+1}
    +\frac{\alpha\lambda_0s}{\alpha+1}
    =
    \frac{\alpha(\lambda_0+\lambda_1)s}{\alpha+1}.
\]
Therefore, the limit of $t$ times the expression
inside braces in \eqref{eq:rl-telegraph-covariance}
is
\[
\begin{aligned}
    &\frac{\alpha(\lambda_0+\lambda_1)s}{\alpha+1}
    \Biggl[
        {}_1F_1\bigl(
            1;\alpha+2;-(\lambda_0+\lambda_1)s
        \bigr)
    \\
    &\hspace{34mm}
        -\frac{(\lambda_0-\lambda_1)s}{\alpha+2}
        {}_1F_1\bigl(
            2;\alpha+3;-(\lambda_0+\lambda_1)s
        \bigr)
    \Biggr].
\end{aligned}
\]
Multiplying by the remaining prefactor
\[
    \frac{4\lambda_0s^\alpha}
         {\Gamma(\alpha+1)^2(\lambda_0+\lambda_1)^2}
\]
and using
\[
    \Gamma(\alpha)\Gamma(\alpha+2)
    =
    \frac{\alpha+1}{\alpha}\Gamma(\alpha+1)^2,
\]
we obtain
\eqref{eq:rl-telegraph-covariance-asymptotics},
with $C_\alpha(s)$ given by
\eqref{eq:rl-telegraph-covariance-asymptotic-constant}.

It remains to prove that $C_\alpha(s)>0$.
Multiplying the expression inside square brackets in
\eqref{eq:rl-telegraph-covariance-asymptotic-constant}
by $\lambda_0+\lambda_1$, we obtain
\[
\begin{aligned}
    &\lambda_0
    \Biggl[
        {}_1F_1\bigl(
            1;\alpha+2;-(\lambda_0+\lambda_1)s
        \bigr)
    \\
    &\hspace{18mm}
        -\frac{(\lambda_0+\lambda_1)s}{\alpha+2}
        {}_1F_1\bigl(
            2;\alpha+3;-(\lambda_0+\lambda_1)s
        \bigr)
    \Biggr]
    \\
    &\quad
    +\lambda_1
    \Biggl[
        {}_1F_1\bigl(
            1;\alpha+2;-(\lambda_0+\lambda_1)s
        \bigr)
    \\
    &\hspace{23mm}
        +\frac{(\lambda_0+\lambda_1)s}{\alpha+2}
        {}_1F_1\bigl(
            2;\alpha+3;-(\lambda_0+\lambda_1)s
        \bigr)
    \Biggr].
\end{aligned}
\]
The second term is strictly positive by
\eqref{eq:app-kummer-integral}.
To establish the positivity of the first term,
the same integral representation gives
\[
    {}_1F_1\bigl(
        1;\alpha+2;-(\lambda_0+\lambda_1)s
    \bigr)
    =
    (\alpha+1)\int_0^1
    e^{-(\lambda_0+\lambda_1)su}(1-u)^\alpha\,du
\]
and
\[
\begin{aligned}
    &{}_1F_1\bigl(
        2;\alpha+3;-(\lambda_0+\lambda_1)s
    \bigr)
    \\
    &\qquad
    =
    (\alpha+1)(\alpha+2)
    \int_0^1
    u e^{-(\lambda_0+\lambda_1)su}
    (1-u)^\alpha\,du.
\end{aligned}
\]
Consequently,
\[
\begin{aligned}
    &{}_1F_1\bigl(
        1;\alpha+2;-(\lambda_0+\lambda_1)s
    \bigr)
    -\frac{(\lambda_0+\lambda_1)s}{\alpha+2}
    {}_1F_1\bigl(
        2;\alpha+3;-(\lambda_0+\lambda_1)s
    \bigr)
    \\
    &\quad
    =
    (\alpha+1)\int_0^1
    \bigl[1-(\lambda_0+\lambda_1)su\bigr]
    e^{-(\lambda_0+\lambda_1)su}
    (1-u)^\alpha\,du.
\end{aligned}
\]
Since
\[
    \frac{d}{du}
    \left(u e^{-(\lambda_0+\lambda_1)su}\right)
    =
    \bigl[1-(\lambda_0+\lambda_1)su\bigr]
    e^{-(\lambda_0+\lambda_1)su},
\]
integration by parts yields
\[
\begin{aligned}
    &(\alpha+1)\int_0^1
    \bigl[1-(\lambda_0+\lambda_1)su\bigr]
    e^{-(\lambda_0+\lambda_1)su}
    (1-u)^\alpha\,du
    \\
    &\qquad
    =
    \alpha(\alpha+1)\int_0^1
    u e^{-(\lambda_0+\lambda_1)su}
    (1-u)^{\alpha-1}\,du
    >0.
\end{aligned}
\]
Indeed, the boundary terms vanish, and the integral
on the right is finite because $\alpha>0$.
Thus both terms in the decomposition above are
strictly positive. Since all the remaining factors
in \eqref{eq:rl-telegraph-covariance-asymptotic-constant}
are positive, we conclude that $C_\alpha(s)>0$.
\end{proof}

We now combine the covariance asymptotics in
Theorem~\ref{thm:rl-telegraph-covariance-asymptotics}
with the three variance regimes in
Theorem~\ref{thm:rl-telegraph-variance-asymptotics}
to determine the large-time behavior of the correlation.

\begin{theorem}[Asymptotic behavior of the correlation]
\label{thm:rl-telegraph-correlation-asymptotics}
Let $0<\alpha<1$ and fix $s>0$.
Let $\rho_\alpha(s,t)$ denote the correlation coefficient
defined in \eqref{eq:rl-telegraph-correlation}, and let
$C_\alpha(s)$ be given by
\eqref{eq:rl-telegraph-covariance-asymptotic-constant}.

If $0<\alpha<1/2$, then
\begin{equation}
    \lim_{t\to+\infty}
    t^{1-\alpha}\rho_\alpha(s,t)
    =
    \frac{C_\alpha(s)}
         {\sqrt{\operatorname{Var}\bigl(X_1^\alpha(s)\bigr)}}
    \left[
        \frac{(\lambda_0+\lambda_1)^{2\alpha+2}
              \cos(\pi\alpha)}
             {4\lambda_0\lambda_1}
    \right]^{1/2}
    >0.
    \label{eq:correlation-asymptotics-subcritical}
\end{equation}
If $\alpha=1/2$, then
\begin{equation}
    \lim_{t\to+\infty}
    \sqrt{t\log t}\,\rho_{1/2}(s,t)
    =
    \frac{C_{1/2}(s)}
         {\sqrt{\operatorname{Var}\bigl(X_1^{1/2}(s)\bigr)}}
    \left[
        \frac{\pi(\lambda_0+\lambda_1)^3}
             {8\lambda_0\lambda_1}
    \right]^{1/2}
    >0.
    \label{eq:correlation-asymptotics-critical}
\end{equation}
If $1/2<\alpha<1$, then
\begin{equation}
    \lim_{t\to+\infty}
    t^{1/2}\rho_\alpha(s,t)
    =
    \frac{C_\alpha(s)}
         {\sqrt{\operatorname{Var}\bigl(X_1^\alpha(s)\bigr)}}
    \left[
        \frac{\Gamma(\alpha)^2(\lambda_0+\lambda_1)^3
              (2\alpha-1)}
             {8\lambda_0\lambda_1}
    \right]^{1/2}
    >0.
    \label{eq:correlation-asymptotics-supercritical}
\end{equation}
\end{theorem}

\begin{proof}
Suppose first that $0<\alpha<1/2$.
By \eqref{eq:rl-telegraph-correlation},
\[
    t^{1-\alpha}\rho_\alpha(s,t)
    =
    \frac{
        t^{1-\alpha}
        \operatorname{Cov}\bigl(
            X_1^\alpha(s),X_1^\alpha(t)
        \bigr)
    }{
        \sqrt{\operatorname{Var}\bigl(X_1^\alpha(s)\bigr)}
        \sqrt{\operatorname{Var}\bigl(X_1^\alpha(t)\bigr)}
    }.
\]
By \eqref{eq:rl-telegraph-covariance-asymptotics},
the numerator converges to $C_\alpha(s)$.
Moreover,
\eqref{eq:variance-asymptotics-subcritical} gives
\[
    \operatorname{Var}\bigl(X_1^\alpha(t)\bigr)
    \longrightarrow
    \frac{4\lambda_0\lambda_1}
         {(\lambda_0+\lambda_1)^{2\alpha+2}
          \cos(\pi\alpha)}.
\]
Since this limit is strictly positive, taking limits
in the quotient proves
\eqref{eq:correlation-asymptotics-subcritical}.

For $\alpha=1/2$ and $t>\max\{s,1\}$, we write
\[
    \sqrt{t\log t}\,\rho_{1/2}(s,t)
    =
    \frac{
        t^{1/2}
        \operatorname{Cov}\bigl(
            X_1^{1/2}(s),X_1^{1/2}(t)
        \bigr)
    }{
        \sqrt{\operatorname{Var}\bigl(X_1^{1/2}(s)\bigr)}
        \sqrt{
            \operatorname{Var}\bigl(X_1^{1/2}(t)\bigr)
            /\log t
        }
    }.
\]
The numerator converges to $C_{1/2}(s)$ by
\eqref{eq:rl-telegraph-covariance-asymptotics},
while \eqref{eq:variance-asymptotics-critical} yields
\[
    \frac{\operatorname{Var}\bigl(X_1^{1/2}(t)\bigr)}
         {\log t}
    \longrightarrow
    \frac{8\lambda_0\lambda_1}
         {\pi(\lambda_0+\lambda_1)^3}.
\]
This proves \eqref{eq:correlation-asymptotics-critical}.

Finally, suppose that $1/2<\alpha<1$.
Rearranging the powers of $t$ in
\eqref{eq:rl-telegraph-correlation}, we obtain
\[
    t^{1/2}\rho_\alpha(s,t)
    =
    \frac{
        t^{1-\alpha}
        \operatorname{Cov}\bigl(
            X_1^\alpha(s),X_1^\alpha(t)
        \bigr)
    }{
        \sqrt{\operatorname{Var}\bigl(X_1^\alpha(s)\bigr)}
        \sqrt{
            \operatorname{Var}\bigl(X_1^\alpha(t)\bigr)
            /t^{2\alpha-1}
        }
    }.
\]
Using \eqref{eq:rl-telegraph-covariance-asymptotics}
and
\[
    \frac{\operatorname{Var}\bigl(X_1^\alpha(t)\bigr)}
         {t^{2\alpha-1}}
    \longrightarrow
    \frac{8\lambda_0\lambda_1}
         {\Gamma(\alpha)^2(\lambda_0+\lambda_1)^3
          (2\alpha-1)},
\]
which follows from
\eqref{eq:variance-asymptotics-supercritical},
gives \eqref{eq:correlation-asymptotics-supercritical}.

In all three cases, the limiting constants are finite
and strictly positive, since $C_\alpha(s)>0$,
$\operatorname{Var}\bigl(X_1^\alpha(s)\bigr)>0$,
and the limiting variance constants are strictly positive.
\end{proof}

Theorem~\ref{thm:rl-telegraph-correlation-asymptotics} determines when the process
satisfies Definition~\ref{def:power-law-dependence}
and identifies the logarithmic correction at
$\alpha=1/2$.

\begin{corollary}[Long-range dependence]
\label{cor:rl-telegraph-lrd}
For $0<\alpha<1/2$, the process $X_1^\alpha$
exhibits long-range dependence in the sense of
Definition~\ref{def:power-law-dependence},
with decay exponent
\[
    d=1-\alpha\in(1/2,1).
\]
For $1/2<\alpha<1$, it exhibits long-range dependence
with decay exponent $d=1/2$.

At $\alpha=1/2$, for every fixed $s>0$,
\[
    \rho_{1/2}(s,t)
    \sim
    \frac{c_{1/2}(s)}{\sqrt{t\log t}},
    \qquad t\to+\infty,
\]
where $c_{1/2}(s)>0$ is the constant on the
right-hand side of
\eqref{eq:correlation-asymptotics-critical}.
This critical case does not satisfy the power-law
condition \eqref{eq:power-law-correlation-limit}.
\end{corollary}

\begin{proof}
For $0<\alpha<1/2$, equation
\eqref{eq:correlation-asymptotics-subcritical}
gives a finite, strictly positive limit with
$d=1-\alpha\in(1/2,1)$.
For $1/2<\alpha<1$, equation
\eqref{eq:correlation-asymptotics-supercritical}
gives a finite, strictly positive limit with $d=1/2$.
Both cases therefore satisfy
Definition~\ref{def:power-law-dependence}
with an exponent in $(0,1)$.

For $\alpha=1/2$, equation
\eqref{eq:correlation-asymptotics-critical}
implies that, for every fixed $s>0$ and every $d>0$,
\[
    t^d\rho_{1/2}(s,t)
    \sim
    c_{1/2}(s)
    \frac{t^{d-1/2}}{\sqrt{\log t}},
    \qquad t\to+\infty.
\]
Consequently,
\[
    \lim_{t\to+\infty}t^d\rho_{1/2}(s,t)
    =
    \begin{cases}
        0,       & 0<d\leq 1/2,\\
        +\infty, & d>1/2.
    \end{cases}
\]
Thus no exponent $d>0$ yields a finite, strictly
positive limit, as required by
\eqref{eq:power-law-correlation-limit}.
\end{proof}

Despite the logarithmic correction at $\alpha=1/2$, the correlation
$\rho_{1/2}(s,t)$ remains nonintegrable in $t$ at infinity for every fixed $s>0$.
Indeed, taking $d=1$ yields $t\rho_{1/2}(s,t)\to+\infty$,
so that $\rho_{1/2}(s,t)>1/t$ for all sufficiently large $t$.

\section{Functional scaling limit}
\label{sec:rl-telegraph-scaling-limit}

For $1/2<\alpha<1$, the variance asymptotics in
\eqref{eq:variance-asymptotics-supercritical} suggest scaling
the centered process at time $Tt$ by $T^{1/2-\alpha}$.
We prove weak convergence in $C([0,1])$, equipped with the uniform
norm, to a Riemann-Liouville Gaussian process.

This result is related to the Poisson-based approximations of Gaussian
processes studied by Delgado and Jolis~\cite{delgado2000weak} and to the
approximations of Liouville fractional Brownian motion considered by
Bardina, Nourdin, Rovira and Tindel~\cite{bardina2010weak}.
For equal switching rates, Theorem~6.6 of L\'opez-Alfonso and
Ratanov~\cite{LopezAlfonsoRatanov2026} yields a Riemann-Liouville
Gaussian limit under Kac's scaling when $\beta=x=0$ in their
fractional Kac--Ornstein--Uhlenbeck model. Here the switching rates may differ,
and \eqref{eq:rl-telegraph-gaussian-limit-process} gives the resulting
scale factor explicitly.

To prove convergence of the finite-dimensional distributions, we
truncate the fractional kernel near its singularity and apply the
functional limit theorem of Pedicone and Cinque~\cite{Pedicone_Cinque_2026} for alternating renewal processes.
The following uniform moment bound for integrals of the centered signal
allows us to remove the truncation and establish tightness.

\begin{lemma}[Uniform moment estimate]
\label{lem:alternating-signal-moment-bound}
For every $p\geq2$, there exists a constant $C_p>0$,
depending only on $p,\lambda_0,\lambda_1$, such that
\begin{equation}
    \mathbb{E}\left|
        \sqrt{T}\int_0^1 f(r)
        \bigl(Y(Tr)-\mathbb{E}[Y(Tr)]\bigr)\,dr
    \right|^p
    \leq C_p\|f\|_{L^2(0,1)}^p
    \label{eq:alternating-signal-moment-bound}
\end{equation}
for every $T>0$ and every real-valued
$f\in L^2(0,1)$.
\end{lemma}

\begin{proof}
Set
\[
    k=\lambda_0+\lambda_1,
    \qquad
    \pi_+=\frac{\lambda_1}{k},
    \qquad
    \pi_-=\frac{\lambda_0}{k},
    \qquad
    m=\pi_+-\pi_-.
\]
The pair $(\pi_+,\pi_-)$ is the stationary distribution
of $Y$, and $m$ is its stationary mean.
Define
\[
    J_T(f)
    =
    \sqrt{T}\int_0^1 f(r)\bigl(Y(Tr)-m\bigr)\,dr.
\]
We first estimate the exponential moments of $J_T(f)$
and then center it with respect to its expectation.

Suppose initially that $f$ is constant on the intervals
of a finite partition of $[0,1]$.
Fix $T>0$ and $\theta\in\mathbb{R}$, and write
\[
    Z(t)=Y(Tt),
    \qquad
    g(y)=y-m,
    \qquad
    a(t)=\theta\sqrt{T}\,f(t).
\]
For $t\in[0,1]$, let
\[
    R(t)=\int_0^t a(r)g(Z(r))\,dr,
    \qquad
    w_\pm(t)
    =
    \mathbb{E}\left[
        e^{R(t)}\mathbf{1}_{\{Z(t)=\pm1\}}
    \right].
\]
Since $R(1)=\theta J_T(f)$, we have
\[
    w_+(1)+w_-(1)=\mathbb{E}e^{\theta J_T(f)}.
\]

We first derive the differential equations satisfied
by $w_+$ and $w_-$.
Let $t$ lie in the interior of an interval on which
$a$ is constant, and take $h>0$ sufficiently small
that $a(r)=a(t)$ for $r\in[t,t+h]$.
Splitting according to the state at time $t$ gives
\[
    w_+(t+h)
    =
    \sum_{y\in\{-1,1\}}
    \mathbb{E}\left[
        e^{R(t)}
        \mathbf{1}_{\{Z(t)=y\}}
        e^{a(t)\int_t^{t+h}g(Z(r))\,dr}
        \mathbf{1}_{\{Z(t+h)=1\}}
    \right].
\]
Let $\mathcal{F}_t^Z=\sigma(Z(r):0\leq r\leq t)$.
For each summand, conditioning on $\mathcal{F}_t^Z$
leaves $e^{R(t)}\mathbf{1}_{\{Z(t)=y\}}$ outside
the conditional expectation. By the Markov property,
the remaining conditional expectation depends only
on $Z(t)$.

More precisely, let $\mathbb{E}_y$ denote expectation
for the chain $Z$, with switching rates
$T\lambda_0,T\lambda_1$, started from $y$.
Then
\[
\begin{aligned}
    w_+(t+h)
    ={}&
    w_+(t)\,
    \mathbb{E}_1\left[
        e^{a(t)\int_0^h g(Z(r))\,dr}
        \mathbf{1}_{\{Z(h)=1\}}
    \right]\\
    &+
    w_-(t)\,
    \mathbb{E}_{-1}\left[
        e^{a(t)\int_0^h g(Z(r))\,dr}
        \mathbf{1}_{\{Z(h)=1\}}
    \right].
\end{aligned}
\]

Since $g(1)=2\pi_-$, paths starting from $1$
and making no jump before time $h$ contribute
\[
    e^{2a(t)\pi_-h}e^{-T\lambda_0h}
\]
to the first expectation.
Any other path starting and ending at $1$
must make at least two jumps.
In that case, the first two holding times are both at most $h$.
By independence, the probability of at least two jumps is bounded by
\[
    (1-e^{-T\lambda_0 h})(1-e^{-T\lambda_1 h})
    \leq T^2\lambda_0\lambda_1 h^2.
\]
Since $|g|\leq2$, the contribution of these paths is at most
$e^{2|a(t)|h}T^2\lambda_0\lambda_1 h^2$.
Dividing by $h$ and using the contribution of the paths with no jumps,
we obtain
\[
    \lim_{h\downarrow0}\frac{1}{h}
    \left(
    \mathbb{E}_1\left[
        e^{a(t)\int_0^h g(Z(r))\,dr}
        \mathbf{1}_{\{Z(h)=1\}}
    \right]-1\right)
    =2a(t)\pi_--T\lambda_0.
\]
For the second expectation, \eqref{eq:mean_signal_initial_y} gives
\[
    \frac{\mathbb{P}_{-1}\{Z(h)=1\}}{h}
    =\frac{\pi_+(1-e^{-Tkh})}{h}
    \longrightarrow T\lambda_1
    \qquad\text{as }h\downarrow0.
\]
Since
\[
    e^{-2|a(t)|h}
    \leq
    e^{a(t)\int_0^h g(Z(r))\,dr}
    \leq
    e^{2|a(t)|h},
\]
it follows that
\[
    \lim_{h\downarrow0}\frac{1}{h}
    \mathbb{E}_{-1}\left[
        e^{a(t)\int_0^h g(Z(r))\,dr}
        \mathbf{1}_{\{Z(h)=1\}}
    \right]
    =T\lambda_1.
\]
These limits give the right derivative of $w_+$.
Since $Z$ almost surely has no jump at a fixed time, $w_\pm$
are continuous by dominated convergence. Starting at $t-h$
therefore gives the same left derivative.
Repeating the argument for $w_-$, with $g(-1)=-2\pi_+$, yields
\begin{equation}
    \begin{cases}
        w_+'(t)
        =
        \bigl(-T\lambda_0+2a(t)\pi_-\bigr)w_+(t)
        +T\lambda_1w_-(t),\\[2mm]
        w_-'(t)
        =
        T\lambda_0w_+(t)
        +\bigl(-T\lambda_1-2a(t)\pi_+\bigr)w_-(t),
    \end{cases}
    \label{eq:exponential-weight-system}
\end{equation}
with $w_+(0)=1$ and $w_-(0)=0$.
The functions $w_\pm$ are absolutely continuous on $[0,1]$,
and \eqref{eq:exponential-weight-system} holds almost everywhere.

To estimate their sum, define
\[
    S(t)
    =
    \frac{w_+(t)^2}{\pi_+}
    +
    \frac{w_-(t)^2}{\pi_-}.
\]
By Cauchy--Schwarz,
\[
    \bigl(w_+(t)+w_-(t)\bigr)^2
    \leq
    (\pi_++\pi_-)
    \left(
        \frac{w_+(t)^2}{\pi_+}
        +
        \frac{w_-(t)^2}{\pi_-}
    \right)
    =S(t).
\]
Since $w_\pm(t)\geq0$, it follows that
$w_+(t)+w_-(t)\leq\sqrt{S(t)}$.

We now differentiate $S$, omitting the argument $t$
for brevity. Substituting
\eqref{eq:exponential-weight-system} and using
$\lambda_0=k\pi_-$ and $\lambda_1=k\pi_+$, we obtain
\[
\begin{aligned}
    S'
    &=
    \frac{2w_+w_+'}{\pi_+}
    +
    \frac{2w_-w_-'}{\pi_-}\\
    &=
    -2Tk\frac{\pi_-}{\pi_+}w_+^2
    +4Tk\,w_+w_-
    -2Tk\frac{\pi_+}{\pi_-}w_-^2\\
    &\qquad
    +4a\frac{\pi_-}{\pi_+}w_+^2
    -4a\frac{\pi_+}{\pi_-}w_-^2\\
    &=
    -\frac{2Tk}{\pi_+\pi_-}
        (\pi_-w_+-\pi_+w_-)^2\\
    &\qquad
    +\frac{4a}{\pi_+\pi_-}
        (\pi_-w_+-\pi_+w_-)
        (\pi_-w_++\pi_+w_-).
\end{aligned}
\]
Another application of Cauchy--Schwarz gives
\[
\begin{aligned}
    (\pi_-w_++\pi_+w_-)^2
    &\leq
    (\pi_-^2\pi_++\pi_+^2\pi_-)
    \left(
        \frac{w_+^2}{\pi_+}
        +
        \frac{w_-^2}{\pi_-}
    \right)\\
    &=\pi_+\pi_-S.
\end{aligned}
\]
Writing
\[
    D=\frac{|\pi_-w_+-\pi_+w_-|}
            {\sqrt{\pi_+\pi_-}},
\]
and completing the square, we therefore find
\[
\begin{aligned}
    S'
    &\leq -2TkD^2+4|a|D\sqrt{S}\\
    &=
    -2Tk\left(
        D-\frac{|a|\sqrt{S}}{Tk}
    \right)^2
    +\frac{2a^2}{Tk}S\\
    &\leq \frac{2\theta^2}{k}f(t)^2S.
\end{aligned}
\]
Since $S(0)=1/\pi_+$, Gronwall's inequality yields
\[
    S(1)
    \leq
    \frac1{\pi_+}
    \exp\left(
        \frac{2\theta^2}{k}\|f\|_2^2
    \right),
\]
where $\|\cdot\|_2$ denotes the norm in $L^2(0,1)$.
Taking square roots, we obtain
\begin{equation}
    \mathbb{E}e^{\theta J_T(f)}
    \leq
    \frac1{\sqrt{\pi_+}}
    \exp\left(
        \frac{\theta^2}{k}\|f\|_2^2
    \right).
    \label{eq:alternating-signal-exponential-bound}
\end{equation}

To extend this estimate to $f\in L^2(0,1)$,
choose piecewise constant functions $f_n$
such that $\|f_n-f\|_2\to0$.
For each fixed $T>0$,
\[
    |J_T(f_n)-J_T(f)|
    \leq
    2\sqrt{T}\,\|f_n-f\|_1
    \leq
    2\sqrt{T}\,\|f_n-f\|_2
    \longrightarrow0.
\]
Fatou's lemma then gives
\[
\begin{aligned}
    \mathbb{E}e^{\theta J_T(f)}
    &\leq
    \liminf_{n\to\infty}
    \mathbb{E}e^{\theta J_T(f_n)}\\
    &\leq
    \frac1{\sqrt{\pi_+}}
    \exp\left(
        \frac{\theta^2}{k}\|f\|_2^2
    \right).
\end{aligned}
\]
Thus \eqref{eq:alternating-signal-exponential-bound}
holds for every $f\in L^2(0,1)$
and every $\theta\in\mathbb{R}$.

If $\|f\|_2=0$, the desired moment estimate is immediate.
Otherwise, for $x>0$ and $\theta>0$, exponential
Markov's inequality yields
\[
    \mathbb{P}\{J_T(f)>x\}
    \leq
    \frac1{\sqrt{\pi_+}}
    \exp\left(
        -\theta x+\frac{\theta^2}{k}\|f\|_2^2
    \right).
\]
Choosing $\theta=kx/(2\|f\|_2^2)$, applying the same
argument to $-J_T(f)$, and adding the two bounds gives
\[
    \mathbb{P}\{|J_T(f)|>x\}
    \leq
    \frac2{\sqrt{\pi_+}}
    \exp\left(
        -\frac{kx^2}{4\|f\|_2^2}
    \right).
\]
Therefore, by Tonelli's theorem,
\[
\begin{aligned}
    \mathbb{E}|J_T(f)|^p
    &=
    p\int_0^\infty x^{p-1}
        \mathbb{P}\{|J_T(f)|>x\}\,dx\\
    &\leq
    \frac{2p}{\sqrt{\pi_+}}
    \int_0^\infty
        x^{p-1}
        \exp\left(
            -\frac{kx^2}{4\|f\|_2^2}
        \right)\,dx\\
    &=
    \frac{p}{\sqrt{\pi_+}}
    \Gamma\left(\frac p2\right)
    \left(\frac4k\right)^{p/2}
    \|f\|_2^p.
\end{aligned}
\]

Finally, Fubini's theorem gives
\[
    J_T(f)-\mathbb{E}[J_T(f)]
    =
    \sqrt{T}\int_0^1 f(r)
    \bigl(Y(Tr)-\mathbb{E}[Y(Tr)]\bigr)\,dr.
\]
Using
$|x-y|^p\leq2^{p-1}(|x|^p+|y|^p)$
and Jensen's inequality, we obtain
\[
\begin{aligned}
    \mathbb{E}|J_T(f)-\mathbb{E}[J_T(f)]|^p
    &\leq
    2^{p-1}
    \left(
        \mathbb{E}|J_T(f)|^p
        +
        |\mathbb{E}[J_T(f)]|^p
    \right)\\
    &\leq
    2^p\mathbb{E}|J_T(f)|^p.
\end{aligned}
\]
This proves \eqref{eq:alternating-signal-moment-bound},
with
\[
    C_p
    =
    \frac{2^pp}{\sqrt{\pi_+}}
    \Gamma\left(\frac p2\right)
    \left(\frac4k\right)^{p/2}.
\]
\end{proof}

We now establish convergence of the finite-dimensional
distributions. The proof uses the functional limit theorem
of Pedicone and Cinque~\cite{Pedicone_Cinque_2026} for the integrated signal.
To handle the singular fractional kernel, we first truncate
it away from the singularity and then control the remainder
by Lemma~\ref{lem:alternating-signal-moment-bound}.

\begin{theorem}[Gaussian finite-dimensional limit]
\label{thm:rl-telegraph-gaussian-scaling-limit}
Let $1/2<\alpha<1$, and define
\begin{equation}
    U_T(t)
    =
    T^{1/2-\alpha}
    \left(
        X_1^\alpha(Tt)
        -\mathbb{E}\bigl[X_1^\alpha(Tt)\bigr]
    \right),
    \qquad t\in[0,1].
    \label{eq:rl-telegraph-rescaled-process}
\end{equation}
Then, as $T\to+\infty$,
\begin{equation}
    \{U_T(t)\}_{t\in[0,1]}
    \xrightarrow{\mathrm{f.d.d.}}
    \{Z_\alpha(t)\}_{t\in[0,1]},
    \label{eq:rl-telegraph-gaussian-scaling-limit}
\end{equation}
where
\begin{equation}
    Z_\alpha(t)
    =
    \frac{\sigma}{\Gamma(\alpha)}
    \int_0^t(t-r)^{\alpha-1}\,dB(r),
    \qquad
    \sigma^2
    =
    \frac{8\lambda_0\lambda_1}
         {(\lambda_0+\lambda_1)^3},
    \label{eq:rl-telegraph-gaussian-limit-process}
\end{equation}
and $B$ is a standard Brownian motion.
The stochastic integral is understood in the It\^o sense,
and $\xrightarrow{\mathrm{f.d.d.}}$ denotes convergence
of the finite-dimensional distributions.
\end{theorem}

\begin{proof}
Set
\[
    k=\lambda_0+\lambda_1,
    \qquad
    m=\frac{\lambda_1-\lambda_0}{k},
\]
and define
\[
    A_T(t)
    =
    \frac1{\sqrt T}
    \int_0^{Tt}
    \bigl(Y(u)-\mathbb{E}[Y(u)]\bigr)\,du,
    \qquad t\in[0,1].
\]

The signal $Y$ is an alternating renewal process
with states $1$ and $-1$, starting from $1$.
Its holding times are independent and exponentially
distributed, with rates $\lambda_0$ and $\lambda_1$
in the respective states.
Their second moments are finite, so Theorem~14
of Pedicone and Cinque~\cite{Pedicone_Cinque_2026} applies.
The constants appearing in that theorem are
\[
    \theta
    =
    \frac{1/\lambda_0-1/\lambda_1}
         {1/\lambda_0+1/\lambda_1}
    =m,
    \qquad
    \mu
    =
    \frac12
    \left(\frac1{\lambda_0}+\frac1{\lambda_1}\right)
    =
    \frac{k}{2\lambda_0\lambda_1},
\]
and
\[
    \gamma^2
    =
    \frac12
    \left(
        \frac{(1-m)^2}{\lambda_0^2}
        +
        \frac{(-1-m)^2}{\lambda_1^2}
    \right)
    =
    \frac4{k^2}.
\]
Thus $\gamma^2/\mu=\sigma^2$, and their theorem,
restricted to $[0,1]$, yields
\[
    \widetilde A_T\Longrightarrow\sigma B
    \qquad\text{in }C([0,1]),
    \qquad
    \widetilde A_T(t)
    =
    \frac1{\sqrt T}
    \int_0^{Tt}\bigl(Y(u)-m\bigr)\,du.
\]
Here $\Longrightarrow$ denotes weak convergence
of probability laws, and $C([0,1])$ is equipped
with the uniform norm. By \eqref{eq:mean_signal},
\[
    \widetilde A_T(t)-A_T(t)
    =
    \frac{2\lambda_0}{k^2\sqrt T}
    \bigl(1-e^{-kTt}\bigr).
\]
Consequently,
\[
    \|\widetilde A_T-A_T\|_\infty
    \leq
    \frac{2\lambda_0}{k^2\sqrt T}
    \longrightarrow0.
\]
Since the difference tends to zero uniformly on $[0,1]$,
we apply Theorem~3.1 of Billingsley~\cite{billingsley1999convergence}
to obtain
\begin{equation}
    A_T\Longrightarrow\sigma B
    \qquad\text{in }C([0,1]).
    \label{eq:integrated-signal-brownian-limit}
\end{equation}

A change of variable in
\eqref{eq:rl-telegraph-definition}, together with
Fubini's theorem, gives
\[
    U_T(t)
    =
    \frac{\sqrt T}{\Gamma(\alpha)}
    \int_0^t(t-r)^{\alpha-1}
    \bigl(Y(Tr)-\mathbb{E}[Y(Tr)]\bigr)\,dr.
\]
The representation
\[
    A_T(t)
    =
    \sqrt T\int_0^t
    \bigl(Y(Tr)-\mathbb{E}[Y(Tr)]\bigr)\,dr
\]
shows that its paths are absolutely continuous, with
$|A_T'(r)|\leq 2\sqrt T$ almost everywhere. Hence,
\[
    U_T(t)
    =
    \frac1{\Gamma(\alpha)}
    \int_0^t(t-r)^{\alpha-1}\,dA_T(r),
\]
where the integral is well defined since
\[
    \int_0^t(t-r)^{\alpha-1}|A_T'(r)|\,dr
    \leq \frac{2\sqrt T\,t^\alpha}{\alpha}<\infty.
\]

Since $U_T(0)=Z_\alpha(0)=0$, it suffices to consider
$0<t_1<\cdots<t_d\leq1$.
For $0<\varepsilon<t_1$ and $t\in\{t_1,\ldots,t_d\}$, define
\[
    U_{T,\varepsilon}(t)
    =
    \frac1{\Gamma(\alpha)}
    \int_0^{t-\varepsilon}
    (t-r)^{\alpha-1}\,dA_T(r)
\]
and
\[
    Z_{\alpha,\varepsilon}(t)
    =
    \frac{\sigma}{\Gamma(\alpha)}
    \int_0^{t-\varepsilon}
    (t-r)^{\alpha-1}\,dB(r).
\]
Integration by parts, using $A_T(0)=0$, gives
\[
    U_{T,\varepsilon}(t)
    =
    \frac1{\Gamma(\alpha)}
    \left[
        \varepsilon^{\alpha-1}A_T(t-\varepsilon)
        -(1-\alpha)
        \int_0^{t-\varepsilon}
        (t-r)^{\alpha-2}A_T(r)\,dr
    \right].
\]
For fixed $\varepsilon$, the right-hand side is
a continuous functional of $A_T$ under the uniform
norm: evaluation at $t-\varepsilon$ is continuous,
and the kernel in the remaining integral is integrable
on $[0,t-\varepsilon]$.
The same integration-by-parts identity holds for
$Z_{\alpha,\varepsilon}(t)$ with $A_T$ replaced
by $\sigma B$.
Therefore,
\eqref{eq:integrated-signal-brownian-limit}
and the continuous mapping theorem yield
\begin{equation}
    \bigl(
        U_{T,\varepsilon}(t_1),\ldots,
        U_{T,\varepsilon}(t_d)
    \bigr)
    \Longrightarrow
    \bigl(
        Z_{\alpha,\varepsilon}(t_1),\ldots,
        Z_{\alpha,\varepsilon}(t_d)
    \bigr)
    \label{eq:truncated-fdd-convergence}
\end{equation}
as $T\to+\infty$.

To estimate the truncation errors, set
\[
\begin{aligned}
    R_{T,\varepsilon}(t)
    &:=
    U_T(t)-U_{T,\varepsilon}(t)\\
    &=
    \frac{\sqrt T}{\Gamma(\alpha)}
    \int_{t-\varepsilon}^t
    (t-r)^{\alpha-1}
    \bigl(Y(Tr)-\mathbb{E}[Y(Tr)]\bigr)\,dr.
\end{aligned}
\]
Applying
Lemma~\ref{lem:alternating-signal-moment-bound}
with $p=2$ to the kernel restricted to
$(t-\varepsilon,t)$ gives
\begin{equation}
\begin{aligned}
    \sup_{T>0}
    \mathbb{E}|R_{T,\varepsilon}(t)|^2
    &\leq
    \frac{C_2}{\Gamma(\alpha)^2}
    \int_{t-\varepsilon}^t
    (t-r)^{2\alpha-2}\,dr\\
    &=
    \frac{C_2}
         {\Gamma(\alpha)^2(2\alpha-1)}
    \varepsilon^{2\alpha-1}.
\end{aligned}
    \label{eq:prelimit-truncation-error}
\end{equation}
Likewise, the It\^o isometry gives
\begin{equation}
    \mathbb{E}
    |Z_\alpha(t)-Z_{\alpha,\varepsilon}(t)|^2
    =
    \frac{\sigma^2}
         {\Gamma(\alpha)^2(2\alpha-1)}
    \varepsilon^{2\alpha-1}.
    \label{eq:gaussian-truncation-error}
\end{equation}

Write
\[
    \mathbf U_T=(U_T(t_1),\ldots,U_T(t_d)),
    \qquad
    \mathbf Z=(Z_\alpha(t_1),\ldots,Z_\alpha(t_d)),
\]
and denote their truncated counterparts by
$\mathbf U_{T,\varepsilon}$ and $\mathbf Z_\varepsilon$.
These vectors may all be defined on a common product
probability space without changing their laws.

For each fixed $\varepsilon\in(0,t_1)$,
\eqref{eq:truncated-fdd-convergence} gives
$\mathbf U_{T,\varepsilon}\Longrightarrow
\mathbf Z_\varepsilon$.
Moreover, \eqref{eq:gaussian-truncation-error} implies
$\mathbf Z_\varepsilon\to\mathbf Z$ in $L^2$
as $\varepsilon\downarrow0$.
Finally, for every $\eta>0$, Markov's inequality
and \eqref{eq:prelimit-truncation-error} imply
\[
\begin{aligned}
    \sup_{T>0}
    \mathbb{P}\left\{
        \|\mathbf U_T-\mathbf U_{T,\varepsilon}\|>\eta
    \right\}
    &\leq
    \frac1{\eta^2}
    \sum_{j=1}^d
    \sup_{T>0}\mathbb{E}|R_{T,\varepsilon}(t_j)|^2\\
    &\leq
    \frac{dC_2}
         {\eta^2\Gamma(\alpha)^2(2\alpha-1)}
    \varepsilon^{2\alpha-1}
    \longrightarrow0,
\end{aligned}
\]
where $\|\cdot\|$ is the Euclidean norm.
The second converging together theorem
(see Theorem~3.5 of Resnick~\cite{resnick2007heavy})
yields
$\mathbf U_T\Longrightarrow\mathbf Z$
as $T\to+\infty$.
Since the times were arbitrary, this proves
\eqref{eq:rl-telegraph-gaussian-scaling-limit}.
\end{proof}

We now strengthen the finite-dimensional convergence
to weak convergence in $C([0,1])$.
The key step is an increment estimate obtained from
Lemma~\ref{lem:alternating-signal-moment-bound}.

\begin{corollary}[Functional Gaussian scaling limit]
\label{thm:rl-telegraph-functional-limit}
Let $1/2<\alpha<1$.
The process $Z_\alpha$ admits a continuous modification
and, with this modification,
\[
    U_T\Longrightarrow Z_\alpha
    \qquad\text{in }C([0,1])
    \quad\text{as }T\to+\infty,
\]
where $C([0,1])$ is equipped with the uniform norm.
\end{corollary}

\begin{proof}
For $t\in[0,1]$, let
\[
    K_\alpha(t,r)
    =
    \frac{(t-r)^{\alpha-1}}{\Gamma(\alpha)}
    \quad\text{for }0\leq r<t,
\]
and set $K_\alpha(t,r)=0$ otherwise.
The paths of $U_T$ are continuous, since fractional
integration of a bounded function yields a continuous
function.

For $0\leq s<t\leq1$, put $h=t-s$.
Using $(a-b)^2\leq a^2-b^2$ for $a\geq b\geq0$,
we obtain
\[
\begin{aligned}
    &\Gamma(\alpha)^2
    \|K_\alpha(t,\cdot)-K_\alpha(s,\cdot)\|_2^2\\
    &\quad=
    \int_0^s
    \bigl(v^{\alpha-1}-(v+h)^{\alpha-1}\bigr)^2\,dv
    +\frac{h^{2\alpha-1}}{2\alpha-1}\\
    &\quad\leq
    \frac{s^{2\alpha-1}-t^{2\alpha-1}
          +2h^{2\alpha-1}}{2\alpha-1}
    \leq
    \frac{2h^{2\alpha-1}}{2\alpha-1}.
\end{aligned}
\]
Consequently,
Lemma~\ref{lem:alternating-signal-moment-bound}
gives, for every $p\geq2$,
\[
    \mathbb{E}|U_T(t)-U_T(s)|^p
    \leq
    C_{p,\alpha}|t-s|^{p(\alpha-1/2)},
\]
uniformly in $T$.
Choosing $p>1/(\alpha-1/2)$ and using $U_T(0)=0$,
we apply the moment criterion for tightness
(see Problem~4.11 in Chapter~2 of Karatzas and Shreve~\cite{karatzas1991brownian})
to conclude that
the laws of $U_T$ are tight in $C([0,1])$.

By the It\^o isometry and Gaussian moment estimates,
the same increment bound holds for $Z_\alpha$,
with a possibly different constant.
The Kolmogorov continuity theorem therefore provides
a continuous modification of $Z_\alpha$.
With this modification, the finite-dimensional
convergence established in
Theorem~\ref{thm:rl-telegraph-gaussian-scaling-limit}
and tightness imply, by Theorem~7.1 of
Billingsley~\cite{billingsley1999convergence}, that
\[
    U_T\Longrightarrow Z_\alpha
    \qquad\text{in }C([0,1]).
\]
\end{proof}

\section{Concluding remarks}
\label{sec:concluding-remarks}
\begingroup
\setlength{\parskip}{0pt}
In this paper, we have investigated the second-order properties and the
large-time behavior of the Riemann-Liouville integrated telegraph process
with possibly unequal switching rates. Particular attention has been devoted
to the influence of the order of integration on the dependence structure and
the scaling limit of the process.\par
The critical case \(\alpha=1/2\) deserves further study. The logarithmic growth of the variance suggests a
corresponding normalization of the centered process. At this order,
however, the Riemann-Liouville kernel is no longer square integrable
near its singularity, so the approach adopted in
Section~\ref{sec:rl-telegraph-scaling-limit} cannot be applied directly.\par
A first step would be to study the convergence of the finite-dimensional
distributions of the normalized process as the observation times tend
to infinity with their ratios held fixed. In this setting, the intervals
between observations grow in proportion to the observation times.\par
The work of Iksanov, Kabluchko and Marynych~\cite{IksanovKabluchkoMarynych2016}
on renewal shot noise processes motivates a second line of research.
One could let the interval between two observations grow more slowly
than the observation times themselves. Of particular interest is the
role of this growth rate in the dependence structure of any joint
limit under the same normalization.\par
\endgroup

\hypersetup{bookmarksdepth=section}
\appendix
\numberwithin{equation}{section}

\section{Special functions and auxiliary calculations}
\label{app:special-functions-calculations}

\subsection{Definitions and integral representations}
\label{app:special-functions}

We collect the definitions and integral representations used
in the analysis of the covariance, variance and their large-time
behavior. Throughout this appendix, parameters and arguments
are real unless otherwise stated, and denominator parameters in hypergeometric series are assumed not to be non-positive integers.

The Pochhammer symbol is defined by
\[
    (a)_0=1,
    \qquad
    (a)_n=a(a+1)\cdots(a+n-1),
    \qquad n\geq 1.
\]
We use the notation
\[
    {}_pF_q(a_1,\ldots,a_p;b_1,\ldots,b_q;z)
    =
    \sum_{n=0}^{\infty}
    \frac{(a_1)_n\cdots(a_p)_n}
         {(b_1)_n\cdots(b_q)_n}
    \frac{z^n}{n!},
\]
whenever the series converges. In particular, the defining series of ${}_1F_1$ and ${}_2F_2$
converge for every real $z$, whereas that of ${}_2F_1$
converges for $|z|<1$.

\medskip
\noindent
\textbf{Confluent and generalized hypergeometric functions.}

\medskip
For $r>0$, $\mu,\nu>0$ and $\beta\in\mathbb{R}$,
formula~3.383.1 of Gradshteyn and
Ryzhik~\cite{gradshteyn2014table} gives
\begin{equation}
    \int_0^r
    u^{\nu-1}(r-u)^{\mu-1}e^{\beta u}\,du
    =
    r^{\mu+\nu-1}B(\nu,\mu)
    \,{}_1F_1(\nu;\mu+\nu;\beta r),
    \label{eq:app-beta-exponential}
\end{equation}
where
\[
    B(\nu,\mu)
    =
    \frac{\Gamma(\nu)\Gamma(\mu)}{\Gamma(\nu+\mu)}
\]
is the beta function. In particular, setting $r=1$,
$\nu=a$ and $\mu=c-a$, we obtain
\begin{equation}
    {}_1F_1(a;c;z)
    =
    \frac{\Gamma(c)}{\Gamma(a)\Gamma(c-a)}
    \int_0^1
    e^{zu}u^{a-1}(1-u)^{c-a-1}\,du,
    \qquad c>a>0.
    \label{eq:app-kummer-integral}
\end{equation}

For $d>b>0$, formula~7.512.12 of Gradshteyn and
Ryzhik~\cite{gradshteyn2014table} gives
\begin{equation}
    {}_2F_2(a,b;c,d;z)
    =
    \frac{\Gamma(d)}{\Gamma(b)\Gamma(d-b)}
    \int_0^1
    u^{b-1}(1-u)^{d-b-1}
    {}_1F_1(a;c;zu)\,du.
    \label{eq:app-2f2-integral}
\end{equation}

In particular, for $\alpha>0$,
\begin{equation}
 {}_2F_2(1,2\alpha;\alpha+1,2\alpha+1;z)=
        2\alpha\int_0^1
        u^{2\alpha-1}
        {}_1F_1(1;\alpha+1;zu)\,du.
    \label{eq:app-2f2-alpha-integral}
\end{equation}

By rescaling the integration variable in
formula~7.512.11 of Gradshteyn and
Ryzhik~\cite{gradshteyn2014table}, we obtain
\begin{equation}
  \int_0^r
        u^{c-1}(r-u)^{d-1}
        {}_1F_1(a;c;\beta u)\,du=
        r^{c+d-1}B(c,d)
        \,{}_1F_1(a;c+d;\beta r),
        \qquad r>0,\quad c,d>0.
    \label{eq:app-beta-kummer-convolution}
\end{equation}

For $c>b>0$ and $0\leq x<1$, formula~7.2.1.2 of
Prudnikov, Brychkov and Marichev~\cite{PrudnikovBrychkovMarichev1990}
gives Euler's integral representation of the Gauss hypergeometric function
\begin{equation}
    {}_2F_1(a,b;c;x)
    =
    \frac{\Gamma(c)}{\Gamma(b)\Gamma(c-b)}
    \int_0^1
    u^{b-1}(1-u)^{c-b-1}(1-xu)^{-a}\,du.
    \label{eq:app-gauss-integral}
\end{equation}
The integral also converges at $x=1$ provided
$c-a-b>0$.

\medskip
\noindent
\textbf{The Humbert function $\phi_1$.}

\medskip
Following formula~7.2.4.5 of Prudnikov, Brychkov and Marichev~\cite{PrudnikovBrychkovMarichev1990},
we define the Humbert function $\phi_1$ by the double series
\begin{equation}
    \phi_1(a,b;c;x,z)
    =
    \sum_{m,n\geq 0}
    \frac{(a)_{m+n}(b)_m}{(c)_{m+n}}
    \frac{x^m z^n}{m!\,n!},
    \qquad |x|<1.
    \label{eq:app-phi1-series}
\end{equation}

Regrouping the series gives the representation recorded in
formula~(4.18) of Brychkov and Saad~\cite{BrychkovSaad2012},
\begin{equation}
    \phi_1(a,b;c;x,z)
    =
    \sum_{m=0}^{\infty}
    \frac{(a)_m(b)_m}{(c)_m\,m!}
    x^m\,{}_1F_1(a+m;c+m;z),
    \qquad |x|<1.
    \label{eq:app-phi1-kummer-series}
\end{equation}

For $c>a>0$ and $0\leq x<1$,
formula~7.2.4.48 of Prudnikov, Brychkov and Marichev~\cite{PrudnikovBrychkovMarichev1990}
gives
\begin{equation}
    \phi_1(a,b;c;x,z)
    =
    \frac{\Gamma(c)}{\Gamma(a)\Gamma(c-a)}
    \int_0^1
    e^{zu}u^{a-1}(1-u)^{c-a-1}
    (1-xu)^{-b}\,du.
    \label{eq:app-phi1-integral}
\end{equation}
Under the additional condition $c-a-b>0$, dominated
convergence extends \eqref{eq:app-phi1-integral}
continuously to $x=1$. Specifically, Eq.~(3.5) on p.~15 of
Tremblay and Lavertu~\cite{tremblay1972humbert} gives
\begin{equation}
    \phi_1(a,b;c;1,z)
    =
    \frac{\Gamma(c)\Gamma(c-a-b)}
         {\Gamma(c-a)\Gamma(c-b)}
    \,{}_1F_1(a;c-b;z).
    \label{eq:app-phi1-boundary}
\end{equation}
In particular, taking $a=1$, $b=-\alpha$ and $c=\alpha+2$,
we obtain

\begin{equation}
    \phi_1(1,-\alpha;\alpha+2;1,z)
    =
    \frac{\alpha+1}{2\alpha+1}
    \,{}_1F_1(1;2\alpha+2;z),
    \qquad \alpha>0.
    \label{eq:app-phi1-alpha-boundary}
\end{equation}

\medskip
\noindent
\textbf{The Humbert function $\Xi_1$.}

\medskip
Following formula~7.2.4.10 of Prudnikov, Brychkov and Marichev~\cite{PrudnikovBrychkovMarichev1990},
we define the Humbert function $\Xi_1$ by the double series
\begin{equation}
    \Xi_1(a,a',b;c;x,z)
    =
    \sum_{m,n\geq 0}
    \frac{(a)_m(a')_n(b)_m}{(c)_{m+n}}
    \frac{x^m z^n}{m!\,n!},
    \qquad |x|<1.
    \label{eq:app-xi1-series}
\end{equation}

For $a,a'>0$, $c>a+a'$ and $0\leq x<1$,
the integral representation in formula~(4.4) of
Choi and Hasanov~\cite{choi2011applications} reads
\begin{equation}
    \begin{aligned}
        &\Xi_1(a,a',b;c;x,z)
        \\
        &=
        \frac{\Gamma(c)}
        {\Gamma(a)\Gamma(a')\Gamma(c-a-a')}
        \int_0^1\int_0^1
        e^{z(1-u)\eta}
        u^{a-1}\eta^{a'-1}
        (1-u)^{c-a-1}
        \\
        &\hspace{35mm}\times
        (1-\eta)^{c-a-a'-1}
        (1-xu)^{-b}\,d\eta\,du.
    \end{aligned}
    \label{eq:app-xi1-square-integral}
\end{equation}
The substitution $v=(1-u)\eta$ gives the equivalent
representation
\begin{equation}
    \begin{aligned}
        &\Xi_1(a,a',b;c;x,z)
        \\
        &=
        \frac{\Gamma(c)}
        {\Gamma(a)\Gamma(a')\Gamma(c-a-a')}
        \int_0^1\int_0^{1-u}
        e^{zv}u^{a-1}v^{a'-1}
        \\
        &\hspace{35mm}\times
        (1-u-v)^{c-a-a'-1}
        (1-xu)^{-b}\,dv\,du.
    \end{aligned}
    \label{eq:app-xi1-triangle-integral}
\end{equation}

For the parameters appearing in the covariance formula,
\eqref{eq:app-xi1-square-integral} becomes
\begin{equation}
    \begin{aligned}
        &\Xi_1(1,1,1-\alpha;\alpha+2;x,z)
        \\
        &\qquad=
        \alpha(\alpha+1)
        \int_0^1\int_0^1
        e^{z(1-u)\eta}
        (1-u)^\alpha(1-\eta)^{\alpha-1}
        \\
        &\hspace{43mm}\times
        (1-xu)^{\alpha-1}\,d\eta\,du,
        \qquad \alpha>0,\quad 0\leq x<1.
    \end{aligned}
    \label{eq:app-xi1-alpha-integral}
\end{equation}

This representation extends continuously to $x=1$.
Indeed, if $0<\alpha<1$, then
\[
    (1-xu)^{\alpha-1}
    \leq
    (1-u)^{\alpha-1},
    \qquad 0\leq x\leq 1,\quad 0<u<1,
\]
so the integrand in absolute value is bounded by
a constant multiple of
\[
    (1-u)^{2\alpha-1}(1-\eta)^{\alpha-1},
\]
which is integrable on $(0,1)^2$.
For $\alpha\geq 1$, the bound
\[
    (1-xu)^{\alpha-1}\leq 1
\]
provides an integrable dominating function.
Dominated convergence therefore applies for every
$\alpha>0$.

The boundary extensions in
\eqref{eq:app-phi1-alpha-boundary} and
\eqref{eq:app-xi1-alpha-integral}
justify evaluating the corresponding expressions at
$s/t=1$ when deriving the variance from the covariance.

\subsection{Auxiliary identities}
\label{app:auxiliary-identities}

We collect the identities used to simplify the covariance
and variance formulas. Throughout this subsection,
$\alpha>0$ and $z\in\mathbb{R}$.

We first recall Kummer's transformation, given in formula~13.1.27
of Abramowitz and Stegun~\cite{abramowitz1964handbook},
\begin{equation}
    {}_1F_1(a;c;z)
    =
    e^z\,{}_1F_1(c-a;c;-z).
    \label{eq:app-kummer-transformation}
\end{equation}
We shall also use the identity
\begin{equation}
    1-{}_1F_1(1;b;z)
    =
    -\frac{z}{b}\,{}_1F_1(1;b+1;z),
    \qquad b>0.
    \label{eq:app-kummer-contiguous}
\end{equation}
Indeed, the defining series gives
\[
    {}_1F_1(1;b;z)-1
    =
    \sum_{n=1}^{\infty}\frac{z^n}{(b)_n}
    =
    \frac{z}{b}
    \sum_{n=0}^{\infty}\frac{z^n}{(b+1)_n},
\]
which proves \eqref{eq:app-kummer-contiguous}.

\begin{lemma}
\label{lem:app-phi1-identity}
For $0\leq x\leq 1$, the following identity holds:
\begin{equation}
    \begin{aligned}
        &\phi_1(1,-\alpha;\alpha+1;x,z)
        +
        \frac{\alpha x}{\alpha+1}
        \phi_1(1,1-\alpha;\alpha+2;x,z)
        \\
        &\qquad=
        1+
        \frac{z}{\alpha+1}
        \phi_1(1,-\alpha;\alpha+2;x,z).
    \end{aligned}
    \label{eq:app-phi1-identity}
\end{equation}
\end{lemma}

\begin{proof}
Set
\[
    G(u)=(1-u)^\alpha(1-xu)^\alpha,
    \qquad 0\leq u\leq 1.
\]
The function $G$ is absolutely continuous, with
$G(0)=1$ and $G(1)=0$. Moreover, for almost every
$u\in(0,1)$,
\[
    G'(u)
    =
    -\alpha(1-u)^{\alpha-1}(1-xu)^\alpha
    -\alpha x(1-u)^\alpha(1-xu)^{\alpha-1}.
\]
By \eqref{eq:app-phi1-integral}, the left-hand side
of \eqref{eq:app-phi1-identity} equals
\[
    -\int_0^1 e^{zu}G'(u)\,du.
\]
The integral representations remain valid at $x=1$:
for both functions on the left-hand side,
the boundary integrability condition reduces to
$2\alpha>0$.

Integration by parts yields
\[
    -\int_0^1 e^{zu}G'(u)\,du
    =
    1+z\int_0^1 e^{zu}G(u)\,du.
\]
The conclusion follows from \eqref{eq:app-phi1-integral}
with $a=1$, $b=-\alpha$ and $c=\alpha+2$.
\end{proof}

We next establish the boundary reduction for $\Xi_1$
used in the variance formula.

\begin{lemma}
\label{lem:app-xi1-boundary}
For every $\alpha>0$ and $z\in\mathbb{R}$,
\begin{equation}
    \Xi_1(1,1,1-\alpha;\alpha+2;1,z)
    =
    \frac{\alpha+1}{2\alpha}
    \,{}_2F_2(1,2\alpha;\alpha+1,2\alpha+1;z).
    \label{eq:app-xi1-alpha-boundary}
\end{equation}
\end{lemma}

\begin{proof}
By \eqref{eq:app-xi1-alpha-integral} and its continuous
extension to $x=1$,
\[
    \begin{aligned}
        &\Xi_1(1,1,1-\alpha;\alpha+2;1,z)
        \\
        &\qquad=
        \alpha(\alpha+1)
        \int_0^1\int_0^1
        e^{z(1-u)\eta}
        (1-u)^{2\alpha-1}(1-\eta)^{\alpha-1}
        \,d\eta\,du.
    \end{aligned}
\]
Using \eqref{eq:app-kummer-integral} to evaluate
the inner integral, we obtain
\[
    \Xi_1(1,1,1-\alpha;\alpha+2;1,z)
    =
    (\alpha+1)
    \int_0^1
    (1-u)^{2\alpha-1}
    {}_1F_1(1;\alpha+1;z(1-u))\,du.
\]
The substitution $v=1-u$ gives
\[
    \Xi_1(1,1,1-\alpha;\alpha+2;1,z)
    =
    (\alpha+1)
    \int_0^1
    v^{2\alpha-1}
    {}_1F_1(1;\alpha+1;zv)\,dv.
\]
The conclusion follows from
\eqref{eq:app-2f2-alpha-integral}.
\end{proof}

We finally establish the product identity used in
the reduction of the variance formula.

\begin{lemma}
\label{lem:app-kummer-product}
For every $\alpha>0$ and $z\in\mathbb{R}$,
\begin{equation}
    \begin{aligned}
        &{}_1F_1(1;\alpha+1;z)
        \,{}_1F_1(1;\alpha+1;-z)
        \\
        &\qquad=
        \frac12
        \Big[
            {}_2F_2(1,2\alpha;\alpha+1,2\alpha+1;z) +
            {}_2F_2(1,2\alpha;\alpha+1,2\alpha+1;-z)
        \Big].
    \end{aligned}
    \label{eq:app-kummer-product}
\end{equation}
\end{lemma}

\begin{proof}
By Ramanujan's identity (see formula~(2.09) on p.~246 of
Bailey~\cite{Bailey1928}), with $a=1$, $\rho=\alpha+1$ and $x=z$,
we have
\[
    \begin{aligned}
        &{}_1F_1(1;\alpha+1;z)\,{}_1F_1(1;\alpha+1;-z)\\
        &\quad={}_2F_3\left(
            1,\alpha;\alpha+1,\frac{\alpha+1}{2},\frac{\alpha+2}{2};
            \frac{z^2}{4}
        \right)\\
        &\quad=\sum_{k=0}^{\infty}
        \frac{(\alpha)_k}
             {(\alpha+1)_k(\alpha+1)_{2k}}
        z^{2k}.
    \end{aligned}
\]
Here \({}_2F_3\) denotes the generalized hypergeometric function
defined by the series in Appendix~\ref{app:special-functions}
with $p=2$ and $q=3$.
The last equality follows from the duplication formula
\[
    (\alpha+1)_{2k}
    =4^k
    \left(\frac{\alpha+1}{2}\right)_k
    \left(\frac{\alpha+2}{2}\right)_k.
\]
On the other hand, the defining series of ${}_2F_2$
gives
\[
    \begin{aligned}
        &\frac12
        \Big[
            {}_2F_2(1,2\alpha;\alpha+1,2\alpha+1;z)
            \\
        &\hspace{17mm}
            +
            {}_2F_2(1,2\alpha;\alpha+1,2\alpha+1;-z)
        \Big]
        \\
        &\qquad=
        \sum_{k=0}^{\infty}
        \frac{(2\alpha)_{2k}}
             {(\alpha+1)_{2k}(2\alpha+1)_{2k}}
        z^{2k}.
    \end{aligned}
\]
Since
\[
    \frac{(2\alpha)_{2k}}{(2\alpha+1)_{2k}}
    =
    \frac{\alpha}{\alpha+k}
    =
    \frac{(\alpha)_k}{(\alpha+1)_k},
\]
the two series coincide, proving
\eqref{eq:app-kummer-product}.
\end{proof}

\section{Calculation of the mixed second moment}
\label{app:mixed-moment-calculation}

This appendix provides the detailed evaluation of the
integrals in \eqref{eq:rl-telegraph-integral-contributions},
used in the proof of
Theorem~\ref{thm:rl-telegraph-mixed-moment}.
Throughout, let $\alpha>0$ and $0<s\leq t$.
We retain the regions $D_1,D_2,D_3$ defined in
\eqref{eq:rl-telegraph-integration-regions}
and evaluate their contributions in turn.

\subsection{Contributions over $D_1$}
\label{app:mixed-moment-D1}

On $D_1$, we have $0\leq v\leq u\leq s$.
Thus, \eqref{eq:rl-telegraph-integral-contributions}
takes the form
\begin{equation}
    \begin{aligned}
        I_{1,A}
        &:=
        \int_0^s
        (t-u)^{\alpha-1}e^{-(\lambda_0+\lambda_1)u}
        \left[
            \int_0^u(s-v)^{\alpha-1}\,dv
        \right]du,
        \\
        I_{1,B}
        &:=
        \int_0^s
        (t-u)^{\alpha-1}
        \left[
            \int_0^u
            (s-v)^{\alpha-1}
            e^{-(\lambda_0+\lambda_1)v}\,dv
        \right]du,
        \\
        I_{1,C}
        &:=
        \int_0^s
        (t-u)^{\alpha-1}
        \left[
            \int_0^u
            (s-v)^{\alpha-1}
            e^{-(\lambda_0+\lambda_1)(u-v)}\,dv
        \right]du,
        \\
        I_{1,D}
        &:=
        \int_0^s
        (t-u)^{\alpha-1}
        \left[
            \int_0^u(s-v)^{\alpha-1}\,dv
        \right]du.
    \end{aligned}
    \label{eq:rl-telegraph-integrals-D1}
\end{equation}

Integrating first with respect to $v$ in $I_{1,A}$ gives
\[
    \begin{aligned}
        I_{1,A}
        &=
        \frac{s^\alpha}{\alpha}
        \int_0^s
        (t-u)^{\alpha-1}e^{-(\lambda_0+\lambda_1)u}\,du
        \\
        &\quad-
        \frac{1}{\alpha}
        \int_0^s
        (t-u)^{\alpha-1}(s-u)^\alpha
        e^{-(\lambda_0+\lambda_1)u}\,du.
    \end{aligned}
\]
Setting $u=sw$ in both integrals, we obtain
\[
    \begin{aligned}
        I_{1,A}
        &=
        \frac{s^{\alpha+1}t^{\alpha-1}}{\alpha}
        \int_0^1
        \left(1-\frac{s}{t}w\right)^{\alpha-1}
        e^{-(\lambda_0+\lambda_1)sw}\,dw
        \\
        &\quad-
        \frac{s^{\alpha+1}t^{\alpha-1}}{\alpha}
        \int_0^1
        (1-w)^\alpha
        \left(1-\frac{s}{t}w\right)^{\alpha-1}
        e^{-(\lambda_0+\lambda_1)sw}\,dw.
    \end{aligned}
\]
Applying \eqref{eq:app-phi1-integral} with
$a=1$, $b=1-\alpha$, and $c=2$ and $c=\alpha+2$,
respectively, yields
\begin{equation}
    \begin{aligned}
        I_{1,A}
        &=
        \frac{s^{\alpha+1}t^{\alpha-1}}{\alpha}
        \phi_1\!\left(
            1,1-\alpha;2;
            \frac{s}{t},-(\lambda_0+\lambda_1)s
        \right)
        \\
        &\quad-
        \frac{s^{\alpha+1}t^{\alpha-1}}
             {\alpha(\alpha+1)}
        \phi_1\!\left(
            1,1-\alpha;\alpha+2;
            \frac{s}{t},-(\lambda_0+\lambda_1)s
        \right).
    \end{aligned}
    \label{eq:rl-telegraph-I1A}
\end{equation}
The boundary extension of \eqref{eq:app-phi1-integral}
also justifies this calculation when $s=t$:
the condition $c-a-b>0$ becomes $\alpha>0$
and $2\alpha>0$, respectively. Changing the order of integration in $I_{1,B}$ gives
\[
    I_{1,B}
    =
    \int_0^s
    (s-v)^{\alpha-1}e^{-(\lambda_0+\lambda_1)v}
    \left[
        \int_v^s(t-u)^{\alpha-1}\,du
    \right]dv.
\]
Evaluating the inner integral, we obtain
\[
    \begin{aligned}
        I_{1,B}
        &=
        \frac{1}{\alpha}
        \int_0^s
        (s-v)^{\alpha-1}(t-v)^\alpha
        e^{-(\lambda_0+\lambda_1)v}\,dv
        \\
        &\quad-
        \frac{(t-s)^\alpha}{\alpha}
        \int_0^s
        (s-v)^{\alpha-1}
        e^{-(\lambda_0+\lambda_1)v}\,dv.
    \end{aligned}
\]
In the first integral, setting $v=sw$ and applying
\eqref{eq:app-phi1-integral} with
$a=1$, $b=-\alpha$, and $c=\alpha+1$ yields
\[
    \begin{aligned}
        &\int_0^s
        (s-v)^{\alpha-1}(t-v)^\alpha
        e^{-(\lambda_0+\lambda_1)v}\,dv
        \\
        &\quad=
        s^\alpha t^\alpha
        \int_0^1
        (1-w)^{\alpha-1}
        \left(1-\frac{s}{t}w\right)^\alpha
        e^{-(\lambda_0+\lambda_1)sw}\,dw
        \\
        &\quad=
        \frac{s^\alpha t^\alpha}{\alpha}
        \phi_1\!\left(
            1,-\alpha;\alpha+1;
            \frac{s}{t},-(\lambda_0+\lambda_1)s
        \right).
    \end{aligned}
\]
The second integral is evaluated by
\eqref{eq:app-beta-exponential} with
$r=s$, $\nu=1$, $\mu=\alpha$, and
$\beta=-(\lambda_0+\lambda_1)$.
Consequently,
\begin{equation}
    \begin{aligned}
        I_{1,B}
        &=
        \frac{s^\alpha t^\alpha}{\alpha^2}
        \phi_1\!\left(
            1,-\alpha;\alpha+1;
            \frac{s}{t},-(\lambda_0+\lambda_1)s
        \right)
        \\
        &\quad-
        \frac{s^\alpha(t-s)^\alpha}{\alpha^2}
        {}_1F_1\!\left(
            1;\alpha+1;-(\lambda_0+\lambda_1)s
        \right).
    \end{aligned}
    \label{eq:rl-telegraph-I1B}
\end{equation}
This expression also holds for $s=t$, since
$c-a-b=2\alpha>0$ in the application of
\eqref{eq:app-phi1-integral}. We next evaluate $I_{1,C}$. Changing the order of
integration and splitting the inner integral gives
\[
    \begin{aligned}
        I_{1,C}
        &=
        \int_0^s
        (s-v)^{\alpha-1}e^{(\lambda_0+\lambda_1)v}
        \left[
            \int_v^s
            (t-u)^{\alpha-1}e^{-(\lambda_0+\lambda_1)u}\,du
        \right]dv
        \\
        &=
        \left[
            \int_0^s
            (t-u)^{\alpha-1}e^{-(\lambda_0+\lambda_1)u}\,du
        \right]
        \left[
            \int_0^s
            (s-v)^{\alpha-1}e^{(\lambda_0+\lambda_1)v}\,dv
        \right]
        \\
        &\quad-
        \int_0^s
        (s-v)^{\alpha-1}e^{(\lambda_0+\lambda_1)v}
        \left[
            \int_0^v
            (t-u)^{\alpha-1}e^{-(\lambda_0+\lambda_1)u}\,du
        \right]dv.
    \end{aligned}
\]
Applying \eqref{eq:app-phi1-integral} to the integrals
with respect to $u$, and
\eqref{eq:app-beta-exponential} to the second factor,
we obtain
\begin{equation}
    \begin{aligned}
        I_{1,C}
        &=
        \frac{s^{\alpha+1}t^{\alpha-1}}{\alpha}
        \phi_1\!\left(
            1,1-\alpha;2;
            \frac{s}{t},-(\lambda_0+\lambda_1)s
        \right)
        {}_1F_1\!\left(
            1;\alpha+1;(\lambda_0+\lambda_1)s
        \right)
        \\
        &\quad-
        t^{\alpha-1}
        \int_0^s
        (s-v)^{\alpha-1}v\,e^{(\lambda_0+\lambda_1)v}
        \phi_1\!\left(
            1,1-\alpha;2;
            \frac{v}{t},-(\lambda_0+\lambda_1)v
        \right)dv.
    \end{aligned}
    \label{eq:rl-telegraph-I1C-intermediate}
\end{equation}

For $0\leq v<t$, the expansion
\eqref{eq:app-phi1-kummer-series}, followed by
\eqref{eq:app-kummer-transformation}, yields
\begin{equation}
    \begin{aligned}
        &e^{(\lambda_0+\lambda_1)v}
        \phi_1\!\left(
            1,1-\alpha;2;
            \frac{v}{t},-(\lambda_0+\lambda_1)v
        \right)
        \\
        &\quad=
        \sum_{k=0}^{\infty}
        \frac{(1)_k(1-\alpha)_k}{(2)_k\,k!}
        \left(\frac{v}{t}\right)^k
        {}_1F_1\!\left(
            1;k+2;(\lambda_0+\lambda_1)v
        \right).
    \end{aligned}
    \label{eq:rl-telegraph-I1C-expansion}
\end{equation}
To justify termwise integration, note that
\eqref{eq:app-kummer-integral} implies
\[
    0<
    {}_1F_1\!\left(
        1;k+2;(\lambda_0+\lambda_1)v
    \right)
    \leq e^{(\lambda_0+\lambda_1)s},
    \qquad 0\leq v\leq s.
\]
Set $b_k=|(1-\alpha)_k|/k!$. For $k+1>\alpha$,
$b_{k+1}=b_k(k+1-\alpha)/(k+1)$.
Thus, for integers $n\geq m\geq0$ with $m+1>\alpha$,
\[
    \sum_{k=m}^n\frac{|(1-\alpha)_k|}{(k+1)!}
    =\frac{b_m-b_{n+1}}{\alpha}\leq\frac{b_m}{\alpha}.
\]
Since $(1)_k/((2)_k\,k!)=1/(k+1)!$ and $v/t\leq1$,
the sum of the absolute values of the integrands is
bounded by a constant times $v(s-v)^{\alpha-1}$,
which is integrable on $(0,s)$.
Thus termwise integration is valid, including when $s=t$,
since \eqref{eq:rl-telegraph-I1C-expansion} holds almost
everywhere on the integration interval.

Consequently, the integral term subtracted in
\eqref{eq:rl-telegraph-I1C-intermediate} equals
\[
    \begin{aligned}
        &t^{\alpha-1}
        \sum_{k=0}^{\infty}
        \frac{(1)_k(1-\alpha)_k}{(2)_k\,k!\,t^k}
        \int_0^s
        v^{k+1}(s-v)^{\alpha-1}
        {}_1F_1\!\left(
            1;k+2;(\lambda_0+\lambda_1)v
        \right)dv.
    \end{aligned}
\]
Using \eqref{eq:app-beta-kummer-convolution} with
$a=1$, $c=k+2$, $d=\alpha$, $r=s$, and
$\beta=\lambda_0+\lambda_1$, we have
\[
    \begin{aligned}
        &\int_0^s
        v^{k+1}(s-v)^{\alpha-1}
        {}_1F_1\!\left(
            1;k+2;(\lambda_0+\lambda_1)v
        \right)dv
        \\
        &\quad=
        s^{k+\alpha+1}B(k+2,\alpha)
        {}_1F_1\!\left(
            1;k+\alpha+2;(\lambda_0+\lambda_1)s
        \right).
    \end{aligned}
\]
Since
\[
    \frac{B(k+2,\alpha)}{(2)_k}
    =
    \frac{1}{\alpha(\alpha+1)(\alpha+2)_k},
\]
the subtracted term becomes
\[
    \begin{aligned}
        &\frac{t^{\alpha-1}s^{\alpha+1}}{\alpha(\alpha+1)}
        \sum_{k=0}^{\infty}
        \frac{(1)_k(1-\alpha)_k}{(\alpha+2)_k\,k!}
        \left(\frac{s}{t}\right)^k
        {}_1F_1\!\left(
            1;k+\alpha+2;(\lambda_0+\lambda_1)s
        \right)
        \\
        &\quad=
        \frac{t^{\alpha-1}s^{\alpha+1}}{\alpha(\alpha+1)}
        \sum_{k,m\geq0}
        \frac{(1)_k(1-\alpha)_k(1)_m}
             {(\alpha+2)_{k+m}}
        \frac{(s/t)^k}{k!}
        \frac{\bigl((\lambda_0+\lambda_1)s\bigr)^m}{m!}.
    \end{aligned}
\]
Here we used
$(\alpha+2)_k(\alpha+2+k)_m=(\alpha+2)_{k+m}$.
The double series is absolutely convergent even at $s=t$:
the sum of its absolute values is bounded by
\[
    e^{(\lambda_0+\lambda_1)s}
    \sum_{k=0}^{\infty}
    \frac{|(1-\alpha)_k|}{(\alpha+2)_k}<\infty.
\]
Indeed, $(\alpha+2)_k\geq(2)_k=(k+1)!$, so convergence
follows from the bound on the partial sums obtained above.
This bound also gives continuity as $s/t$ increases
to $1$, consistently with the boundary extension
of \eqref{eq:app-xi1-alpha-integral}.

Recognizing \eqref{eq:app-xi1-series} and substituting
into \eqref{eq:rl-telegraph-I1C-intermediate}, we conclude
that
\begin{equation}
    \begin{aligned}
        I_{1,C}
        &=
        \frac{s^{\alpha+1}t^{\alpha-1}}{\alpha}
        \phi_1\!\left(
            1,1-\alpha;2;
            \frac{s}{t},-(\lambda_0+\lambda_1)s
        \right)
        {}_1F_1\!\left(
            1;\alpha+1;(\lambda_0+\lambda_1)s
        \right)
        \\
        &\quad-
        \frac{s^{\alpha+1}t^{\alpha-1}}
             {\alpha(\alpha+1)}
        \Xi_1\!\left(
            1,1,1-\alpha;\alpha+2;
            \frac{s}{t},(\lambda_0+\lambda_1)s
        \right).
    \end{aligned}
    \label{eq:rl-telegraph-I1C}
\end{equation}
Finally, integrating first with respect to $v$ in
$I_{1,D}$ gives
\[
    \begin{aligned}
        I_{1,D}
        &=
        \frac{s^\alpha}{\alpha}
        \int_0^s(t-u)^{\alpha-1}\,du
        -
        \frac{1}{\alpha}
        \int_0^s(t-u)^{\alpha-1}(s-u)^\alpha\,du
        \\
        &=
        \frac{s^\alpha}{\alpha^2}
        \left[t^\alpha-(t-s)^\alpha\right]
        -
        \frac{t^{\alpha-1}s^{\alpha+1}}{\alpha}
        \int_0^1
        (1-w)^\alpha
        \left(1-\frac{s}{t}w\right)^{\alpha-1}\,dw,
    \end{aligned}
\]
where we set $u=sw$ in the second integral.
Applying \eqref{eq:app-gauss-integral} with
$a=1-\alpha$, $b=1$, $c=\alpha+2$, and $x=s/t$,
and using the symmetry of ${}_2F_1$ in its first
two parameters, we obtain
\begin{equation}
    \begin{aligned}
        I_{1,D}
        &=
        \frac{s^\alpha}{\alpha^2}
        \left[t^\alpha-(t-s)^\alpha\right]
        \\
        &\quad-
        \frac{t^{\alpha-1}s^{\alpha+1}}
             {\alpha(\alpha+1)}
        {}_2F_1\!\left(
            1,1-\alpha;\alpha+2;\frac{s}{t}
        \right).
    \end{aligned}
    \label{eq:rl-telegraph-I1D}
\end{equation}
This evaluation remains valid for $s=t$, since
$c-a-b=2\alpha>0$. Equivalently, at $s=t$
the integrand on $(0,1)$ reduces to
$(1-w)^{2\alpha-1}$, which is integrable
for every $\alpha>0$. 

\subsection{Contributions over $D_2$}
\label{app:mixed-moment-D2}

On $D_2$, we have $0\leq u\leq v\leq s$.
Thus, \eqref{eq:rl-telegraph-integral-contributions}
takes the form
\begin{equation}
    \begin{aligned}
        I_{2,A}
        &=
        \int_0^s
        (t-u)^{\alpha-1}
        \left[
            \int_u^s
            (s-v)^{\alpha-1}
            e^{-(\lambda_0+\lambda_1)v}\,dv
        \right]du,
        \\
        I_{2,B}
        &=
        \int_0^s
        (t-u)^{\alpha-1}e^{-(\lambda_0+\lambda_1)u}
        \left[
            \int_u^s(s-v)^{\alpha-1}\,dv
        \right]du,
        \\
        I_{2,C}
        &=
        \int_0^s
        (t-u)^{\alpha-1}
        \left[
            \int_u^s
            (s-v)^{\alpha-1}
            e^{-(\lambda_0+\lambda_1)(v-u)}\,dv
        \right]du,
        \\
        I_{2,D}
        &=
        \int_0^s
        (t-u)^{\alpha-1}
        \left[
            \int_u^s(s-v)^{\alpha-1}\,dv
        \right]du.
    \end{aligned}
    \label{eq:rl-telegraph-integrals-D2}
\end{equation}

Changing the order of integration in $I_{2,A}$ gives
\[
    \begin{aligned}
        I_{2,A}
        &=
        \int_0^s
        (s-v)^{\alpha-1}e^{-(\lambda_0+\lambda_1)v}
        \left[
            \int_0^v(t-u)^{\alpha-1}\,du
        \right]dv
        \\
        &=
        \frac{t^\alpha}{\alpha}
        \int_0^s
        (s-v)^{\alpha-1}e^{-(\lambda_0+\lambda_1)v}\,dv
        \\
        &\quad-
        \frac{1}{\alpha}
        \int_0^s
        (s-v)^{\alpha-1}(t-v)^\alpha
        e^{-(\lambda_0+\lambda_1)v}\,dv.
    \end{aligned}
\]
Both integrals have already been evaluated in the
calculation leading to \eqref{eq:rl-telegraph-I1B}.
Specifically, \eqref{eq:app-beta-exponential} applies
to the first with $r=s$, $\nu=1$, $\mu=\alpha$,
and $\beta=-(\lambda_0+\lambda_1)$.
For the second, the substitution $v=sw$ and
\eqref{eq:app-phi1-integral} with
$a=1$, $b=-\alpha$, and $c=\alpha+1$ yield
\begin{equation}
    \begin{aligned}
        I_{2,A}
        &=
        \frac{s^\alpha t^\alpha}{\alpha^2}
        \Bigg[
            {}_1F_1\!\left(
                1;\alpha+1;-(\lambda_0+\lambda_1)s
            \right)
        \\
        &\hspace{32mm}
            -
            \phi_1\!\left(
                1,-\alpha;\alpha+1;
                \frac{s}{t},-(\lambda_0+\lambda_1)s
            \right)
        \Bigg].
    \end{aligned}
    \label{eq:rl-telegraph-I2A}
\end{equation}
The boundary case $s=t$ is covered by the same
integrability condition $c-a-b=2\alpha>0$
used in \eqref{eq:rl-telegraph-I1B}. Integrating first with respect to $v$ in $I_{2,B}$ gives
\[
    \begin{aligned}
        I_{2,B}
        &=
        \frac{1}{\alpha}
        \int_0^s
        (t-u)^{\alpha-1}(s-u)^\alpha
        e^{-(\lambda_0+\lambda_1)u}\,du
        \\
        &=
        \frac{t^{\alpha-1}s^{\alpha+1}}{\alpha}
        \int_0^1
        (1-w)^\alpha
        \left(1-\frac{s}{t}w\right)^{\alpha-1}
        e^{-(\lambda_0+\lambda_1)sw}\,dw,
    \end{aligned}
\]
where we set $u=sw$.
This is the integral appearing in the second term
of the calculation leading to
\eqref{eq:rl-telegraph-I1A}.
Applying \eqref{eq:app-phi1-integral} with
$a=1$, $b=1-\alpha$, and $c=\alpha+2$, we obtain
\begin{equation}
    I_{2,B}
    =
    \frac{t^{\alpha-1}s^{\alpha+1}}{\alpha(\alpha+1)}
    \phi_1\!\left(
        1,1-\alpha;\alpha+2;
        \frac{s}{t},-(\lambda_0+\lambda_1)s
    \right).
    \label{eq:rl-telegraph-I2B}
\end{equation}
As in \eqref{eq:rl-telegraph-I1A}, the condition
$c-a-b=2\alpha>0$ ensures validity also when $s=t$. For $I_{2,C}$, changing the order of integration gives
\[
    I_{2,C}
    =
    \int_0^s
    (s-v)^{\alpha-1}e^{-(\lambda_0+\lambda_1)v}
    \left[
        \int_0^v
        (t-u)^{\alpha-1}e^{(\lambda_0+\lambda_1)u}\,du
    \right]dv.
\]
By \eqref{eq:app-phi1-integral},
\[
    I_{2,C}
    =
    t^{\alpha-1}
    \int_0^s
    (s-v)^{\alpha-1}v\,e^{-(\lambda_0+\lambda_1)v}
    \phi_1\!\left(
        1,1-\alpha;2;
        \frac{v}{t},(\lambda_0+\lambda_1)v
    \right)dv.
\]
We proceed as in the calculation of $I_{1,C}$,
with the sign of the exponential argument reversed.
Using \eqref{eq:app-phi1-kummer-series} and
\eqref{eq:app-kummer-transformation}, we obtain,
for $0\leq v<t$,
\[
    \begin{aligned}
        &e^{-(\lambda_0+\lambda_1)v}
        \phi_1\!\left(
            1,1-\alpha;2;
            \frac{v}{t},(\lambda_0+\lambda_1)v
        \right)
        \\
        &\quad=
        \sum_{k=0}^{\infty}
        \frac{(1)_k(1-\alpha)_k}{(2)_k\,k!}
        \left(\frac{v}{t}\right)^k
        {}_1F_1\!\left(
            1;k+2;-(\lambda_0+\lambda_1)v
        \right).
    \end{aligned}
\]
The termwise integration argument following
\eqref{eq:rl-telegraph-I1C-expansion} applies here as well.
Indeed, \eqref{eq:app-kummer-integral} gives
\[
    0<
    {}_1F_1\!\left(
        1;k+2;-(\lambda_0+\lambda_1)v
    \right)
    \leq1,
    \qquad 0\leq v\leq s.
\]
Therefore,
\[
    \begin{aligned}
        I_{2,C}
        &=
        t^{\alpha-1}
        \sum_{k=0}^{\infty}
        \frac{(1)_k(1-\alpha)_k}{(2)_k\,k!\,t^k}
        \\
        &\qquad\times
        \int_0^s
        v^{k+1}(s-v)^{\alpha-1}
        {}_1F_1\!\left(
            1;k+2;-(\lambda_0+\lambda_1)v
        \right)dv.
    \end{aligned}
\]
Applying \eqref{eq:app-beta-kummer-convolution} with
$a=1$, $c=k+2$, $d=\alpha$, $r=s$, and
$\beta=-(\lambda_0+\lambda_1)$ yields
\[
    \begin{aligned}
        I_{2,C}
        &=
        \frac{t^{\alpha-1}s^{\alpha+1}}
             {\alpha(\alpha+1)}
        \sum_{k=0}^{\infty}
        \frac{(1)_k(1-\alpha)_k}
             {(\alpha+2)_k\,k!}
        \left(\frac{s}{t}\right)^k
        \\
        &\qquad\qquad\times
        {}_1F_1\!\left(
            1;k+\alpha+2;-(\lambda_0+\lambda_1)s
        \right).
    \end{aligned}
\]
Expanding ${}_1F_1$ and recognizing
\eqref{eq:app-xi1-series}, we conclude that
\begin{equation}
    I_{2,C}
    =
    \frac{t^{\alpha-1}s^{\alpha+1}}
         {\alpha(\alpha+1)}
    \Xi_1\!\left(
        1,1,1-\alpha;\alpha+2;
        \frac{s}{t},-(\lambda_0+\lambda_1)s
    \right).
    \label{eq:rl-telegraph-I2C}
\end{equation}
The absolute convergence estimates used in the derivation
of \eqref{eq:rl-telegraph-I1C} are unchanged by reversing
the sign of the argument. Hence the identification
with $\Xi_1$ remains valid also for $s=t$. Finally, integrating first with respect to $v$ in
$I_{2,D}$ yields
\[
    I_{2,D}
    =
    \frac{1}{\alpha}
    \int_0^s
    (t-u)^{\alpha-1}(s-u)^\alpha\,du.
\]
This integral was evaluated in the derivation of
\eqref{eq:rl-telegraph-I1D}.
Specifically, setting $u=sw$ and applying
\eqref{eq:app-gauss-integral} with
$a=1-\alpha$, $b=1$, $c=\alpha+2$, and $x=s/t$
gives
\begin{equation}
    I_{2,D}
    =
    \frac{t^{\alpha-1}s^{\alpha+1}}
         {\alpha(\alpha+1)}
    {}_2F_1\!\left(
        1,1-\alpha;\alpha+2;\frac{s}{t}
    \right).
    \label{eq:rl-telegraph-I2D}
\end{equation}
As in \eqref{eq:rl-telegraph-I1D}, the condition
$c-a-b=2\alpha>0$ ensures validity also at $s=t$.

\subsection{Contributions over $D_3$}
\label{app:mixed-moment-D3}

On $D_3$, we have $0\leq v\leq s\leq u\leq t$.
Thus, \eqref{eq:rl-telegraph-integral-contributions}
takes the form
\begin{equation}
    \begin{aligned}
        I_{3,A}
        &=
        \int_s^t
        (t-u)^{\alpha-1}e^{-(\lambda_0+\lambda_1)u}
        \left[
            \int_0^s(s-v)^{\alpha-1}\,dv
        \right]du,
        \\
        I_{3,B}
        &=
        \int_s^t
        (t-u)^{\alpha-1}
        \left[
            \int_0^s
            (s-v)^{\alpha-1}
            e^{-(\lambda_0+\lambda_1)v}\,dv
        \right]du,
        \\
        I_{3,C}
        &=
        \int_s^t
        (t-u)^{\alpha-1}
        \left[
            \int_0^s
            (s-v)^{\alpha-1}
            e^{-(\lambda_0+\lambda_1)(u-v)}\,dv
        \right]du,
        \\
        I_{3,D}
        &=
        \int_s^t
        (t-u)^{\alpha-1}
        \left[
            \int_0^s(s-v)^{\alpha-1}\,dv
        \right]du.
    \end{aligned}
    \label{eq:rl-telegraph-integrals-D3}
\end{equation}

Integrating with respect to $v$ in $I_{3,A}$ and
writing the remaining integral as a difference gives
\[
    \begin{aligned}
        I_{3,A}
        &=
        \frac{s^\alpha}{\alpha}
        \int_s^t
        (t-u)^{\alpha-1}e^{-(\lambda_0+\lambda_1)u}\,du
        \\
        &=
        \frac{s^\alpha}{\alpha}
        \Bigg[
            \int_0^t
            (t-u)^{\alpha-1}e^{-(\lambda_0+\lambda_1)u}\,du
        \\
        &\hspace{32mm}
            -
            \int_0^s
            (t-u)^{\alpha-1}e^{-(\lambda_0+\lambda_1)u}\,du
        \Bigg].
    \end{aligned}
\]
The first integral is evaluated by
\eqref{eq:app-beta-exponential} with
$r=t$, $\nu=1$, $\mu=\alpha$, and
$\beta=-(\lambda_0+\lambda_1)$.
The second was evaluated in the derivation of
\eqref{eq:rl-telegraph-I1A}, using
\eqref{eq:app-phi1-integral} with
$a=1$, $b=1-\alpha$, and $c=2$.
Consequently,
\begin{equation}
    \begin{aligned}
        I_{3,A}
        &=
        \frac{s^\alpha t^\alpha}{\alpha^2}
        {}_1F_1\!\left(
            1;\alpha+1;-(\lambda_0+\lambda_1)t
        \right)
        \\
        &\quad-
        \frac{s^{\alpha+1}t^{\alpha-1}}{\alpha}
        \phi_1\!\left(
            1,1-\alpha;2;
            \frac{s}{t},-(\lambda_0+\lambda_1)s
        \right).
    \end{aligned}
    \label{eq:rl-telegraph-I3A}
\end{equation}
When $s=t$, the two integrals in the difference
coincide, so $I_{3,A}=0$, consistently with the
fact that $D_3$ has zero area. For $I_{3,B}$, separating the two integrations gives
\[
    \begin{aligned}
        I_{3,B}
        &=
        \left[
            \int_s^t(t-u)^{\alpha-1}\,du
        \right]
        \left[
            \int_0^s
            (s-v)^{\alpha-1}e^{-(\lambda_0+\lambda_1)v}\,dv
        \right]
        \\
        &=
        \frac{(t-s)^\alpha}{\alpha}
        \int_0^s
        (s-v)^{\alpha-1}e^{-(\lambda_0+\lambda_1)v}\,dv.
    \end{aligned}
\]
Applying \eqref{eq:app-beta-exponential} with
$r=s$, $\nu=1$, $\mu=\alpha$, and
$\beta=-(\lambda_0+\lambda_1)$ yields
\begin{equation}
    I_{3,B}
    =
    \frac{s^\alpha(t-s)^\alpha}{\alpha^2}
    {}_1F_1\!\left(
        1;\alpha+1;-(\lambda_0+\lambda_1)s
    \right).
    \label{eq:rl-telegraph-I3B}
\end{equation}
This expression also gives $I_{3,B}=0$ when $s=t$. For $I_{3,C}$, factoring the exponential gives
\[
    \begin{aligned}
        I_{3,C}
        &=
        \left[
            \int_s^t
            (t-u)^{\alpha-1}e^{-(\lambda_0+\lambda_1)u}\,du
        \right]
        \left[
            \int_0^s
            (s-v)^{\alpha-1}e^{(\lambda_0+\lambda_1)v}\,dv
        \right]
        \\
        &=
        \Bigg[
            \int_0^t
            (t-u)^{\alpha-1}e^{-(\lambda_0+\lambda_1)u}\,du
            -
            \int_0^s
            (t-u)^{\alpha-1}e^{-(\lambda_0+\lambda_1)u}\,du
        \Bigg]
        \\
        &\qquad\times
        \int_0^s
        (s-v)^{\alpha-1}e^{(\lambda_0+\lambda_1)v}\,dv.
    \end{aligned}
\]
The difference in brackets was evaluated in the
derivation of \eqref{eq:rl-telegraph-I3A}.
For the remaining integral,
\eqref{eq:app-beta-exponential} with
$r=s$, $\nu=1$, $\mu=\alpha$, and
$\beta=\lambda_0+\lambda_1$ gives
\[
    \int_0^s
    (s-v)^{\alpha-1}e^{(\lambda_0+\lambda_1)v}\,dv
    =
    \frac{s^\alpha}{\alpha}
    {}_1F_1\!\left(
        1;\alpha+1;(\lambda_0+\lambda_1)s
    \right).
\]
Therefore,
\begin{equation}
    \begin{aligned}
        I_{3,C}
        &=
        \frac{s^\alpha t^\alpha}{\alpha^2}
        {}_1F_1\!\left(
            1;\alpha+1;-(\lambda_0+\lambda_1)t
        \right)
        {}_1F_1\!\left(
            1;\alpha+1;(\lambda_0+\lambda_1)s
        \right)
        \\
        &\quad-
        \frac{s^{\alpha+1}t^{\alpha-1}}{\alpha}
        \phi_1\!\left(
            1,1-\alpha;2;
            \frac{s}{t},-(\lambda_0+\lambda_1)s
        \right)
        {}_1F_1\!\left(
            1;\alpha+1;(\lambda_0+\lambda_1)s
        \right).
    \end{aligned}
    \label{eq:rl-telegraph-I3C}
\end{equation}
When $s=t$, the difference of integrals vanishes,
and hence $I_{3,C}=0$. Finally, $I_{3,D}$ factors into two elementary integrals:
\begin{equation}
    \begin{aligned}
        I_{3,D}
        &=
        \left[
            \int_s^t(t-u)^{\alpha-1}\,du
        \right]
        \left[
            \int_0^s(s-v)^{\alpha-1}\,dv
        \right]
        \\
        &=
        \frac{s^\alpha(t-s)^\alpha}{\alpha^2}.
    \end{aligned}
    \label{eq:rl-telegraph-I3D}
\end{equation}
This expression is valid also for $s=t$, when
$I_{3,D}=0$. \subsection{Recombination of the contributions}
\label{app:mixed-moment-recombination}

We now collect the contributions in
\eqref{eq:rl-telegraph-mixed-moment-decomposition}.
Combining \eqref{eq:rl-telegraph-I1A},
\eqref{eq:rl-telegraph-I2A}, and
\eqref{eq:rl-telegraph-I3A}, and subtracting
\eqref{eq:rl-telegraph-I1B},
\eqref{eq:rl-telegraph-I2B}, and
\eqref{eq:rl-telegraph-I3B}, we obtain
\begin{equation}
    \begin{aligned}
        \sum_{j=1}^3(I_{j,A}-I_{j,B})
        &=
        \frac{s^\alpha t^\alpha}{\alpha^2}
        \Bigg[
            {}_1F_1\!\left(
                1;\alpha+1;-(\lambda_0+\lambda_1)s
            \right)
        \\
        &\quad+
            {}_1F_1\!\left(
                1;\alpha+1;-(\lambda_0+\lambda_1)t
            \right)
        \\
        &\quad-
            2\phi_1\!\left(
                1,-\alpha;\alpha+1;
                \frac{s}{t},-(\lambda_0+\lambda_1)s
            \right)
        \\
        &\quad-
            \frac{2\alpha s}{(\alpha+1)t}
            \phi_1\!\left(
                1,1-\alpha;\alpha+2;
                \frac{s}{t},-(\lambda_0+\lambda_1)s
            \right)
        \Bigg].
    \end{aligned}
    \label{eq:rl-telegraph-sum-AB}
\end{equation}
Here the terms involving
$\phi_1(1,1-\alpha;2;s/t,-(\lambda_0+\lambda_1)s)$
cancel between $I_{1,A}$ and $I_{3,A}$,
while the terms containing $(t-s)^\alpha$
cancel between $I_{1,B}$ and $I_{3,B}$.

Similarly, the products of $\phi_1$ and ${}_1F_1$
in \eqref{eq:rl-telegraph-I1C} and
\eqref{eq:rl-telegraph-I3C} cancel.
Adding \eqref{eq:rl-telegraph-I2C} therefore gives
\begin{equation}
    \begin{aligned}
        \sum_{j=1}^3 I_{j,C}
        &=
        \frac{s^\alpha t^\alpha}{\alpha^2}
        {}_1F_1\!\left(
            1;\alpha+1;-(\lambda_0+\lambda_1)t
        \right)
        {}_1F_1\!\left(
            1;\alpha+1;(\lambda_0+\lambda_1)s
        \right)
        \\
        &\quad-
        \frac{s^{\alpha+1}t^{\alpha-1}}{\alpha(\alpha+1)}
        \Bigg[
            \Xi_1\!\left(
                1,1,1-\alpha;\alpha+2;
                \frac{s}{t},(\lambda_0+\lambda_1)s
            \right)
        \\
        &\hspace{43mm}
            -
            \Xi_1\!\left(
                1,1,1-\alpha;\alpha+2;
                \frac{s}{t},-(\lambda_0+\lambda_1)s
            \right)
        \Bigg].
    \end{aligned}
    \label{eq:rl-telegraph-sum-C}
\end{equation}
Finally, summing \eqref{eq:rl-telegraph-I1D},
\eqref{eq:rl-telegraph-I2D}, and
\eqref{eq:rl-telegraph-I3D} yields
\begin{equation}
    \sum_{j=1}^3 I_{j,D}
    =
    \frac{s^\alpha t^\alpha}{\alpha^2}.
    \label{eq:rl-telegraph-sum-D}
\end{equation}

Substituting \eqref{eq:rl-telegraph-sum-AB},
\eqref{eq:rl-telegraph-sum-C}, and
\eqref{eq:rl-telegraph-sum-D} into
\eqref{eq:rl-telegraph-mixed-moment-decomposition}
gives
\begin{equation}
    \begin{aligned}
        &\mathbb{E}\bigl[X_1^\alpha(s)X_1^\alpha(t)\bigr]
        \\
        &=
        \frac{s^\alpha t^\alpha}
             {\alpha^2\Gamma(\alpha)^2(\lambda_0+\lambda_1)^2}
        \Bigg\{
        2\lambda_0(\lambda_0-\lambda_1)
        \Bigg[
            {}_1F_1\!\left(
                1;\alpha+1;-(\lambda_0+\lambda_1)s
            \right)
        \\
        &\qquad+
            {}_1F_1\!\left(
                1;\alpha+1;-(\lambda_0+\lambda_1)t
            \right)
        \\
        &\qquad-
            2\phi_1\!\left(
                1,-\alpha;\alpha+1;
                \frac{s}{t},-(\lambda_0+\lambda_1)s
            \right)
        \\
        &\qquad-
            \frac{2\alpha s}{(\alpha+1)t}
            \phi_1\!\left(
                1,1-\alpha;\alpha+2;
                \frac{s}{t},-(\lambda_0+\lambda_1)s
            \right)
        \Bigg]
        \\
        &\qquad-
        \frac{4\alpha\lambda_0\lambda_1s}{(\alpha+1)t}
        \Bigg[
            \Xi_1\!\left(
                1,1,1-\alpha;\alpha+2;
                \frac{s}{t},(\lambda_0+\lambda_1)s
            \right)
        \\
        &\hspace{48mm}
            -
            \Xi_1\!\left(
                1,1,1-\alpha;\alpha+2;
                \frac{s}{t},-(\lambda_0+\lambda_1)s
            \right)
        \Bigg]
        \\
        &\qquad+
        4\lambda_0\lambda_1
        \,{}_1F_1\!\left(
            1;\alpha+1;-(\lambda_0+\lambda_1)t
        \right)
        {}_1F_1\!\left(
            1;\alpha+1;(\lambda_0+\lambda_1)s
        \right)
        \\
        &\qquad+
        (\lambda_0-\lambda_1)^2
        \Bigg\}.
    \end{aligned}
    \label{eq:app-mixed-moment-before-reduction}
\end{equation}
This is the expression used in the proof of
Theorem~\ref{thm:rl-telegraph-mixed-moment}.

\section*{Acknowledgements}
\pdfbookmark[1]{Acknowledgements}{acknowledgements}
The author is a member of the group GNCS of INdAM
(Istituto Nazionale di Alta Matematica).
Generative AI was used to support literature searches, mathematical
derivations and manuscript preparation. The author independently verified
the mathematical arguments and takes full responsibility for the content
of this work.

\pdfbookmark[1]{References}{list-of-references}
\bibliographystyle{plain}
\begingroup
\raggedright
\bibliography{bib}
\endgroup

\end{document}